\documentclass[10pt,letterpaper]{amsart}

\usepackage{amssymb}
\usepackage{amsthm}
\usepackage{epsfig} 
\usepackage{epic,eepic}
\usepackage{xcolor}
\usepackage{comment}
\usepackage{enumitem}
\usepackage{geometry}

\newtheorem{thm}{Theorem}[section]
\newtheorem{prop}[thm]{Proposition}
\newtheorem{lem}[thm]{Lemma}
\newtheorem{cor}[thm]{Corollary}

\theoremstyle{definition}
\newtheorem{definition}[thm]{Definition}
\newtheorem{example}[thm]{Example}
\theoremstyle{remark}
\newtheorem{remark}[thm]{Remark}

\usepackage{hyperref}

\usepackage{esint}

\newcommand{\D}{\mathcal{D}}

\renewcommand{\S}{\mathcal{S}}
\newcommand{\R}{\mathbb{R}}
\newcommand{\p}{\partial}

\renewcommand{\O}{\Omega}
\newcommand{\spt}{\operatorname{spt}}

\newcommand{\eps}{\epsilon}

\newcommand{\sgn}{\operatorname{sgn}}

\renewcommand{\tt}[1]{\text{#1}}

\numberwithin{equation}{section}

\begin{document}

\title[Vortex Minimizers: Stability and Phase Transition]{Mass-Constrained Steady Vortices for the 2D Euler Equations in a Class of Planar Domains: $L^p$ Orbital Stability and Phase Transition}


\author{Zelin Dong}
\address{Department of Mathematics, The Chinese University of Hong Kong, Shatin, NT, Hong Kong SAR}
\email{1155173731@link.cuhk.edu.hk}
 
\author{Chenyun Luo}
\address{Department of Mathematics, The Chinese University of Hong Kong, Shatin, NT, Hong Kong SAR.}
\email{cluo@math.cuhk.edu.hk}

\flushbottom

\begin{abstract}
For the two-dimensional incompressible Euler equations on a class of domains satisfying a \textit{weak finite volume condition}, we establish two main results for every $p>1$ and every $\lambda>\lambda_{\nu,p}$: (i) the $L^p$ orbital stability with respect to a non-empty reference family $S_{\nu,\lambda}(p)$; (ii) the phase transition of $S_{\nu,\lambda}(p)$ along the parameters $p$ and $\nu$. Here $p>1$ is the exponent of the $L^p$-norm, $\nu>0$ the mass bound and $\lambda>0$ the penalty coefficient. For (i), $S_{\nu,\lambda}(p)$ consists of optimizers of the kinetic energy penalized by the $L^p$-norm under a mass constraint on the vorticity with bound $\nu$, each of these minimizers satisfies the Euler--Lagrange equation $|\omega|^{p-2}\omega=\lambda(\psi-\gamma)$ for a constant $\gamma\in\R$, with $\psi-\gamma$ of the sign of $\omega$ on $\{\omega\ne0\}$. No sign condition is imposed on the initial vorticity.

For (ii), we focus on the Lagrange multiplier $\gamma$. The transition is governed by the exponent $p$ and the mass bound $\nu$. For $1<p\leq2$ the mass constraint is saturated for large $\nu$, so that every optimizer has mass exactly $\nu$. For $p>2$, on a bounded domain, there is a finite critical mass $\nu_c=\nu_c(p,\lambda,\D)$ such that for $\nu\geq\nu_c$ the Lagrange multiplier vanishes and $S_{\nu,\lambda}(p)$ reduces to a pair of steady vortices of opposite sign. In addition, for each $\D$, $\nu_c\to|\D|$ as $p\to \infty$.

The half-plane framework of Abe and Choi \cite{abe2022stability} rests on impulse conservation, spatial scaling and horizontal translation, none of which survives in general on these domains. The proof replaces the rearrangement and compactness arguments by the \textit{weak finite volume condition}, and the lost scaling by an explicit trial function.

\end{abstract}

\maketitle

\tableofcontents

\thispagestyle{empty}

\section{Introduction}

\subsection{Background and Motivation}\label{sec:background and motivation}
The two-dimensional Euler equations for the motion of an inviscid, incompressible fluid on a fixed domain $\D\subseteq \R^2_+$ are given in vorticity form by
\begin{align}
    \p_t \omega +u\cdot\nabla \omega&= 0, ~ \quad \omega(x,0)=\omega_0(x) \quad \tt{ in } \D.  \label{eqn:vorticity equation}
\end{align}
Here, $\omega$ is the vorticity of the flow, and the fluid velocity $u$ satisfies the slip boundary condition: 
\begin{align*}
    u\cdot \mathcal{N}=0,
\end{align*}
where \(\mathcal{N}\) is the unit outward normal. When the Biot-Savart law is applicable on $\D$, the velocity $u$ is recovered from $\omega$ in the sense that 
$$u(x,t)=-\nabla^\perp \int_{\D} G(x,y)\omega(y,t)dy,$$
where $\nabla^\perp=(-\p_2,\p_1)$ and $G$ is the Green's function for the Dirichlet problem in $\D$. It will be convenient for us to define the stream function associated with $\omega$:
\begin{align}
    \psi(x,t)=\int_{\D} G(x,y) \omega(y,t)dy, \label{def:stream function}
\end{align}
so that $-u(x,t)=\nabla^\perp \psi$. In addition, in this paper, when conducting a discussion at a fixed time, the time variable $t$ will be omitted, i.e., $\omega (\cdot, t) = \omega (\cdot), \psi (\cdot, t) = \psi (\cdot) $ and $u(\cdot, t) = u(\cdot) $.

A natural question is whether solutions remain stable for long times. In general, the answer is negative. For 2D Euler equations in a disk, Kiselev and Šverák \cite{kiselev2014small} constructed solutions whose vorticity gradient grows double‑exponentially. Similar mechanisms were exploited on the torus $\mathbb{T}^2$ by Zlato{\v{s}} \cite{zlatovs2015exponential}, applied to smooth domains with an axis of symmetry by Xu \cite{xu2016fast}, and also for free-boundary problems by Hu, Luo, and Yao \cite{hu2024small}, demonstrating that instability can occur generically.

Nevertheless, stability can be established for certain domains with suitable classes of initial data. Cao and Wang \cite{cao2021nonlinear} proved nonlinear stability of highly concentrated vortex patches near non‑degenerate minima of the Robin function; Cao, Wan, and Wang \cite{cao2019nonlinear} showed orbital stability for kinetic energy maximizing patches; Choi, Jeong, and Lim \cite{choi2022stability} studied the stability of monotone, nonnegative, and compactly supported vorticities in a half cylinder. Earlier work by Burton \cite{burton2005global} and Turkington \cite{turkington1987evolution} established foundational stability results for vortex patches using rearrangement techniques.

These results have a common shape. A family of steady states is fixed in advance, and one asks whether the flow stays close to it in a norm adapted to the conserved quantities. Two questions are left open. \textbf{(Q1)} The first concerns the domain: which steady states are available, and how is stability to be measured, if the domain is neither the half-plane nor a channel, so that neither the impulse, nor spatial scaling, nor horizontal translation survives. The approach below does not require them to be known explicitly: the reference set is defined variationally, and it is identified only when the mass constraint is slack.

\textbf{(Q2) }The second concerns the family itself, which is usually produced by a variational problem with an explicit solution depending on a parameter, for example, Lamb dipoles and their rescalings, or characteristic functions; see 
\cite{abe2022stability}, \cite{abe2025existence}, \cite{abe2025stability}, \cite{Abe2025StabilityOL}, \cite{abe2026lamb}, \cite{abe2026variational}, \cite{cao2019nonlinear}, \cite{cao2021nonlinear}, \cite{choi2024stability}, and \cite{choi2022stability}. However, in general, minimizers need not be explicit. In that case the structure of the reference family may be out of reach, so that the stability statement concerns a set of reference elements that are not equivalent to one another.

\subsection{The penalized-energy approach} \label{sec:penalized energy}
A variational approach based on minimizing a penalized energy has been successfully applied to prove the orbital stability of vortex patches. Abe and Choi \cite{abe2022stability} established the stability of Lamb dipoles in the half-plane $\R_+^2$ by considering the minimization problem
\begin{align*}
    \widetilde{I}_{\mu,\nu,\lambda}(2)=\inf_{\omega \in \widetilde{K}_{\mu,\nu}}\{-E_{2,\lambda}[\omega]\}, 
\end{align*}
where $\widetilde{K}_{\mu,\nu}$ is a class of admissible vorticities with fixed first moment and bounded $L^1$-norm, and $E_{2,\lambda}$ is the penalized energy. In their setting, $\mu$ is the impulse, $\nu$ the mass bound, $\lambda$ the penalty coefficient, and the argument $2$ is the exponent $p$ of the minimization problem studied there.

In recent years, the approach has been extended in several directions. Choi, Jeong, and Yao \cite{choi2024stability} used the monotonicity of the first moment and pointwise kernel estimates to study the orbital stability of a pair of opposite-signed Lamb dipoles under odd-odd symmetry (odd in each variable), as well as concentrated vortices in a quadrant. Abe, Choi, and Jeong \cite{Abe2025StabilityOL} removed the $L^1$-norm restriction required for stability in \cite{abe2022stability}. Abe, Choi, Jeong, Sim, and Woo \cite{abe2025existence} treated problems with $L^p$-norm structure and proved the existence and stability of Sadovskii vortices.
The remaining works concern other configurations. Abe, Jeong, and Yao \cite{abe2025stability} proved stability of linear superpositions of $N$ Lamb dipoles and of configurations obtained by separating one Lamb dipole from the slower part. Jeong, Qin, and Woo \cite{Jeong2026AVT} developed a variational theory for von Kármán vortex streets. Abe, Choi, Jeong, and Qin \cite{abe2026lamb} established dipole stability in a subdomain without assuming nonnegativity.

What this body of work leaves aside is the structure of the reference set itself. On $\R_+^2$ with $p=2$, the reference set has been proved to consist of Lamb dipoles and their rescalings as soon as the impulse is small compared with the mass bound, see \cite[Theorem 6.1]{abe2022stability}, \cite[Theorem 1.4]{Abe2025StabilityOL} and \cite[Corollary 2.5]{abe2025stability}. However, for domains without a translation-invariant direction, and for general $p>1$, this was not known. Table~\ref{tab:summary} summarizes the stability results in the penalized-energy framework.

\begin{table}[htbp]
    \centering
    \begin{tabular}[htbp]{|c|c|c|c|c|}\hline
    Paper & Domain & $p$ & A priori bound & Result \\\hline 
    Abe–Choi \cite{abe2022stability} & $\R^2_+$ & $p=2$ & $L^1$ & Lamb Dipole Stability \\ \hline
    Abe–Choi–Jeong \cite{Abe2025StabilityOL} & $\R^2_+$ & $p=2$ & \textit{NA} & Lamb Dipole Stability \\ \hline
    Abe–Choi–Jeong–Sim–Woo \cite{abe2025existence} & $\R^2_+$ & $p>1$ & \textit{NA} & Sadovskii Vortex \\ \hline
    Jeong-Qin-Woo \cite{Jeong2026AVT} & $\mathbb{T} \times\R $ & $p=1$ & \textit{NA} & von Kármán vortex streets \\ \hline
    This work & $\D$ & $p>1$ & $L^1$ & $L^p$-norm stability \\ \hline
    \end{tabular}
    \vspace{0 cm}
    \caption{Summary of orbital stability of single vortex configurations in the penalized-energy framework.}
    \label{tab:summary}
    \vspace{-0.5 cm}
\end{table}

In this paper, on a class of domains $\D$ without a translation-invariant direction, we determine, beyond stability, when the $L^1$-norm constraint is saturated. The answer is governed by the exponent $p$ and by the mass bound $\nu$ (and, through $\nu_c$, by $\lambda$ as well); the threshold is stated in Theorem \ref{thm:phase transition}.

The transition in Theorem \ref{thm:phase transition} belongs to the class of variational problems in which the activity of a constraint changes. For the energy-Casimir problems of two-dimensional Euler, Corvellec and Bouchet \cite{corvellec2013} show that such transitions are generic, the type of the bifurcation is decided by the fourth-order coefficient of the Casimir functional around its minimum. The mechanism here is different: the phase is decided by the exponent $p$ and, for $p>2$, by the comparison of $\nu$ with the mass $\nu_c$ of the unconstrained profile, so that $S_{\nu,\lambda}$ collapses to a pair $\lambda^{\frac{1}{p-2}}\{\pm W_p\}$, no bifurcation is involved. The closest precedent is the impulse-constrained family of traveling dipoles in the half-plane, for which Abe, Jeong, Qin and Zhan locate a mass transition at a critical ratio between impulse and mass \cite{abe2026variational}. A threshold in $p$ appears as well in the Sadovskii problem: as mentioned in \cite{abe2025existence}, if one focuses on the penalized structure, the natural scaling under a mass constraint requires $p>4/3$.

The statement proved here is not an extension of \cite{abe2025existence} or \cite{abe2026variational}. From the perspective of the mass constraint, our discussion is independent of the impulse, imposes no sign condition, and introduces a threshold in the exponent $p$. In terms of the mechanism, the transition is produced by amplitude scaling, not by spatial scaling, i.e. the kinetic energy is quadratic in $\omega$, the penalty is of degree $p$, and the two balance only at $p=2$. 

\subsection{Notations and Main results} \label{sec:main results}
The main goal of this paper is to establish $L^p$ orbital stability
with respect to the reference set of a penalized problem, and to describe how that set depends on the mass bound. The two statements are made precise in Theorem \ref{thm:stable wrt minimizer} and Theorem \ref{thm:phase transition}, after the notation is fixed. They answer \textbf{(Q1)} and \textbf{(Q2)}, respectively. We first fix the class of domains.

\begin{definition} \label{def:weak_finite_volume_domain_assumption}
    Let $p>1$. A connected domain $\D$ satisfies the weak finite volume condition for the exponent $p$ if
    \begin{enumerate}
        \item The volume condition,       
            \begin{align}
                \int_{\D}\int_{\D} G(x,y)^q dy \  dx<\infty, \tt{ with } 1/p+1/q=1, \label{def:volume_condition}
            \end{align}
            where $G$ is the Dirichlet Green's function of $\D$ (no explicit formula is needed);
        \item There exists $H_0>0$ such that $\D\subseteq  \R\times(0,H_0)$;
        \item the Biot--Savart law holds on $\D$, that is, the velocity is recovered from the vorticity by $u=-\nabla^{\perp}\psi$ with $\psi$ given by \eqref{def:stream function};
    \end{enumerate}
\end{definition}
\begin{remark}[Green's Function Estimate]
    Since $\D \subseteq \R^2_+$, the Green's function of $\D$ is dominated by that of the half-plane,
    \begin{align}
        0\leq G(x,y) \leq G_{\S}(x,y) \leq G_H(x,y) \tt{ for any } x,y\in \overline{\D}, \label{ineq:comparison between green's function}
    \end{align}
    where $G_S$ and $G_H$ denote the Green's functions of $\S:=\R\times(0,H_0)$ and $\R^2_+$, respectively. This is where the geometry of the strip (Lemma \ref{lem:reduce volume condition}) and of the half-plane (Proposition \ref{prop:estimate for kinetic energy}) enters. 
\end{remark}
\begin{remark}[Coverage Analysis]
    The class of admissible domains is broad. More precisely:
    \begin{enumerate}
        \item [a.] For every $p>1$, every domain that is bounded from above and has finite volume satisfies the first two conditions of Definition \ref{def:weak_finite_volume_domain_assumption}. In particular, this covers all bounded domains and periodic domains. 
        \item [b.] Moreover, the volume condition \eqref{def:volume_condition} and the upper bound assumption are not confined to the finite-area domains described above. The criterion in Section \ref{sec:A sufficient condition for the weak finite volume condition} shows that the volume condition holds whenever
        \begin{align*}
            \int_{\D}\sin\big(\frac{\pi}{H_0}x_2\big)\,dx<\infty,
        \end{align*}
        which is the case for a considerable class of domains of infinite area, such as the one in Example \ref{ex:infinite} below. In particular, the class includes some unbounded domains with $|\D|=+\infty$.
        \item [c.] The domains on which the Biot–Savart law is applicable include, but are not limited to, simply connected domains with (piecewise) smooth boundary \cite{lacave2019euler} and non-smooth domains satisfying the weak tangency condition discussed in \cite{gerard2013two} and \cite{galdi2011introduction}.
    \end{enumerate}   
\end{remark}

Throughout the paper we consider the following penalized problem. 

\begin{definition}
    Let $p>1$, $0 \leq \nu < \infty$ and $\lambda>0$. We define
    \begin{itemize}
        \item The functionals: The penalized energy $E_{p,\lambda}$ is the difference between the kinetic energy $E$ and the $L^p$-norm, 
        \begin{align}
            E_{p,\lambda}[\omega]=E[\omega]-\frac{1}{p\lambda}\|\omega\|_{p}^p, \tt{ where } E[\omega]=\frac{1}{2}\int_{\D}\int_{\D}G(x,y)\omega(x)\omega(y)dxdy. \label{def:definition of kinetic energy and penalized functional}
        \end{align}
        \item The admissible space:
        \begin{align*}
            K_{\nu}(p)=\left\{\omega\in L^p(\D) \mid \|\omega\|_1 \leq \nu  \right\}.
        \end{align*}
        \item The minimization problem:
            \begin{align}
                I_{\nu,\lambda}(p)=\inf_{\omega \in K_{\nu}(p)}\{-E_{p,\lambda}[\omega]\}. \label{def:minimizing problem}
            \end{align}
        \item The reference family: The set of all minimizers of the problem \eqref{def:minimizing problem} in the admissible space.
        \begin{align*}
            S_{\nu,\lambda}(p)=\left\{\omega\in K_{\nu}(p) \mid -E_{p,\lambda}[\omega]=I_{\nu,\lambda}(p)  \right\}.
        \end{align*}
    \end{itemize}
\end{definition}

In the sequel, we suppress $p$ and write $K_{\nu}=K_{\nu}(p), \ I_{\nu,\lambda} = I_{\nu,\lambda}(p)$ and $S_{\nu,\lambda} = S_{\nu,\lambda}(p)$ when $p$ is fixed. Throughout this paper, $C$ denotes a general constant depending on $p$ and $\D$, whose value may change from line to line. Both main results below are stated under a lower bound on $\lambda$, namely the threshold $\lambda_{\nu,p}$ appearing in the abstract and defined below.

\begin{definition}\label{def:threshold of lambda}
    Let $p>1$ and $\nu>0$. We set
    \[
        \lambda_{\nu,p}
        =\frac{2}{p}\inf \left\{\,
        c_0^{\,p-2}|\Sigma|\left( \int_{\Sigma}\int_{\Sigma} G(x,y)\,dx\,dy \right)^{-1}
        \Bigg| \ \Sigma\subseteq\D\ \text{measurable},\ 0<|\Sigma|<\infty,\ 0<c_0\leq \nu/|\Sigma|
        \,\right\},
    \]
    where $|\cdot|$ denotes the Lebesgue measure. The infimum above is taken over $\Sigma$ and $c_0$.
\end{definition}
The definition of $\lambda_{\nu,p}$ is motivated by testing the penalized energy with the trial functions $\omega_0=c_0\textbf{1}_{\Sigma}$: for $\Sigma$ and $c_0$ as in Definition \ref{def:threshold of lambda},
\[
    E_{p,\lambda}[\omega_0]>0
    \quad\Longleftrightarrow\quad
    \lambda>\frac{2}{p}c_0^{\,p-2}|\Sigma|\left(\int_{\Sigma}\int_{\Sigma}G(x,y)\,dx\,dy\right)^{-1}.
\]
Taking the infimum over $(\Sigma,c_0)$ as in Definition \ref{def:threshold of lambda} shows that, for $\lambda>\lambda_{\nu,p}$, some admissible $\omega_0$ satisfies $E_{p,\lambda}[\omega_0]>0$, hence $I_{\nu,\lambda}\le -E_{p,\lambda}[\omega_0]<0$.
Also, we note that
\begin{itemize}
    \item $\lambda_{\nu,p}=0$ whenever $p>2$,
    \item for each fixed $p\in (1,2)$ and each fixed $\Sigma$, the infimum over $c_0$ is attained at $c_0=\nu/|\Sigma|$, and
    \item $\lambda_{\nu,2}$  is identical for all $\nu$.
\end{itemize}

We can now state the two main results: the orbital stability with respect to the reference set in Theorem \ref{thm:stable wrt minimizer}, and the phase transition of the minimizers' structure in Theorem \ref{thm:phase transition}. Both assume $\lambda>\lambda_{\nu,p}$ with $\lambda_{\nu,p}$ as in Definition \ref{def:threshold of lambda}. 


\begin{thm}\label{thm:stable wrt minimizer}
    Let $p>1$, $\D$ satisfy Definition \ref{def:weak_finite_volume_domain_assumption}, $\nu>0$ and { $\lambda>\lambda_{\nu,p}$}. The set $S_{\nu,\lambda}(p)$ is orbitally stable in the sense that: for any $\epsilon>0$, there exists $\delta>0$ such that $\forall ~ \xi_0\in C_c^{\infty}(\D), ~ \|\xi_0\|_1 \leq \nu$ and 
    \begin{align*}
        \inf_{\omega\in S_{\nu,\lambda}}\Big\{ \|\xi_0-\omega\|_{p} \Big\}\leq \delta,
    \end{align*}
    then the solution $\xi(t)$ with initial data $\xi(0)=\xi_0$ of \eqref{eqn:vorticity equation} satisfies: for all $t \in [0,T_{\text{lifespan}})$,
    \begin{align}
        \inf_{\omega\in S_{\nu,\lambda}}\Big\{ \|\xi(t)-\omega\|_{p}\Big\}\leq \epsilon, \label{eqn:stable result}
    \end{align}
    where $T_{\text{lifespan}}$ denotes the lifespan of the solution to \eqref{eqn:vorticity equation} in \(\D\) with initial data \(\xi_0\).
\end{thm}

\begin{thm}\label{thm:phase transition}
    Let $p>1$, $\nu>0$ and { $\lambda>\lambda_{\nu,p}$}. Set $\nu_c=\nu_c(p,\lambda,\D)\in(0,\infty]$ by
    \begin{align*}
        \nu_c = \infty, \quad \text{for all } \ p\in(1,2], \quad \nu_c=\lambda^\frac{1}{p-2}c_{\D,1}(p), \quad \text{for all }  \ p>2,
    \end{align*}
    and assume one of the following:
    \begin{itemize}
        \item $p\in(1,2]$ and $\D$ satisfies Definition \ref{def:weak_finite_volume_domain_assumption};
        \item $p>2$, $\D$ satisfies Definition \ref{def:weak_finite_volume_domain_assumption} and is bounded.
    \end{itemize}
    Then
    \begin{enumerate}
        \item $\|\omega\|_1=\min\{\nu,\nu_c\}$ for any $\omega\in S_{\nu,\lambda}(p)$;
        \item if $\nu<\nu_c$ then $\gamma>0$ for every nonnegative $\omega\in S_{\nu,\lambda}$, and $\gamma<0$ for every nonpositive one. Here $\gamma=\gamma(\omega)$ is the Lagrange multiplier.
    \end{enumerate}
    In addition, if $p>2$, $\D$ is bounded and $\nu\geq\nu_c$, then $\gamma=0$,
    \begin{align*}
        I_{\nu,\lambda}(p)=-\frac{p-2}{2p}\lambda^{\frac{2}{p-2}}c_{\D,2}(p), \qquad S_{\nu,\lambda}=\lambda^{\frac{1}{p-2}}\{\pm W_p\},
    \end{align*}
    where $W_p\geq 0$ and
    \begin{align*}
        -\Delta\Phi_p=W_p=\Phi_p^{\frac{1}{p-1}}\ \text{in }\D,\quad \Phi_p=0\ \text{on }\partial\D,
    \end{align*}
    with $c_{\D,1}(p)=\|W_p\|_1$ and $c_{\D,2}(p)=\int_\D \Phi_p W_p\,dx$.
\end{thm}

\begin{figure}[htbp]
    \centering
    \hspace{-1 cm}
    \includegraphics[width=0.9\linewidth]{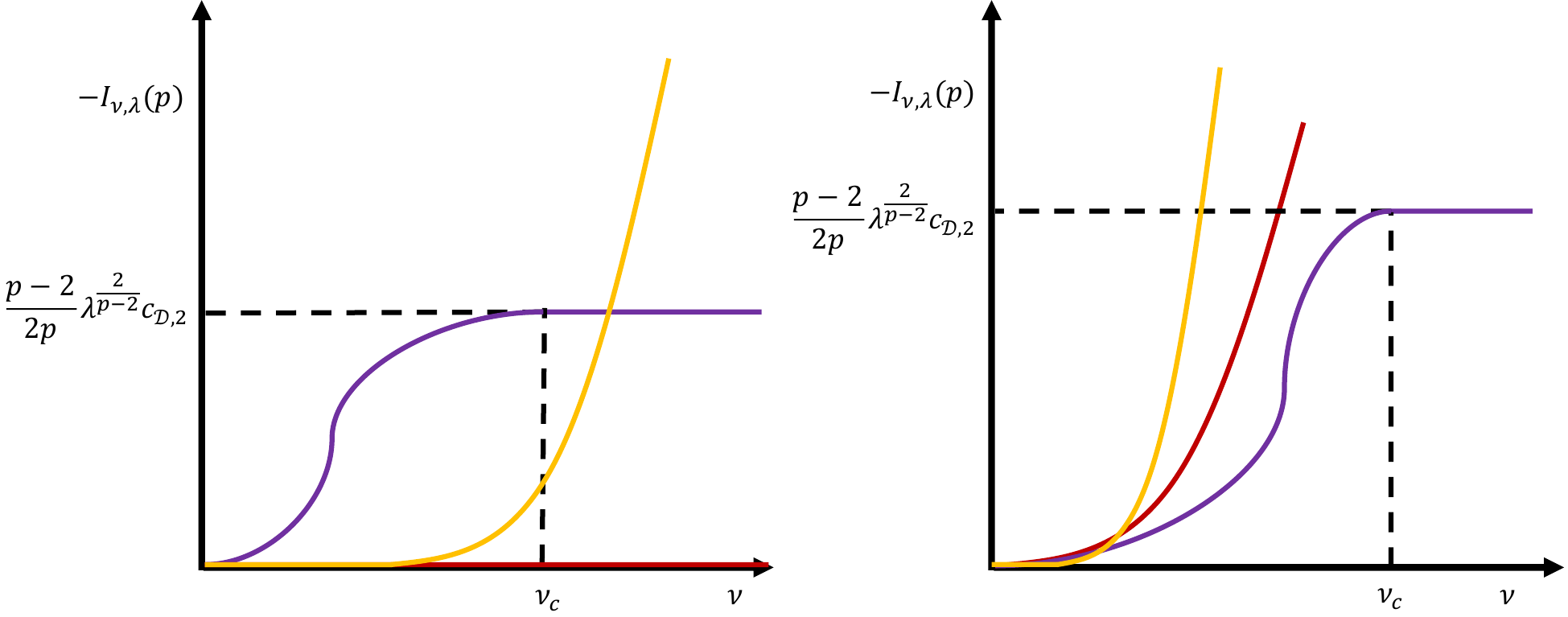}
    \vspace{-0.3 cm}
    \caption{Schematic diagram of $-I_{\nu,\lambda}$ against $\nu$ for bounded $\D$. LHS: Small $\lambda$; RHS: Large $\lambda$. $1<p<2$ (yellow), $p=2$ (red) and $p>2$ (purple).}
    \label{fig:Schematic_diagram_of_I_nu_lambda}
    \vspace{-0.2 cm}
\end{figure}

\begin{remark}\label{rem:shape of I}
    Together with Theorem \ref{thm:phase transition}, the following description of the map $\nu\mapsto I_{\nu,\lambda}$ locates the threshold. For $p>2$ and bounded $\D$ the map is strictly decreasing on $(0,\nu_c)$ and equal to the constant $I_{\infty,\lambda}$ of the unconstrained problem, see \eqref{def:unconstrained problem}, on $[\nu_c,\infty)$ (Corollary \ref{cor:monotonicity}); for $p\in(1,2]$ it is non-increasing on all of $(0,\infty)$. In both cases it is continuous (Proposition \ref{prop:continuous of I_nu}), and the resulting picture is shown in Figure \ref{fig:Schematic_diagram_of_I_nu_lambda}. The flat part is precisely the range of $\nu$ for which $\gamma=0$.
\end{remark}

As shown in \cite{abe2022stability} and \cite{abe2026variational}, when the domain under consideration is the half-plane and the $L^1$-norm constraint $\nu$ is sufficiently large, a family of explicit functions, i.e., Lamb dipoles, is orbitally stable. When $\nu>|\D|$, the reference set can be made explicit. By Proposition \ref{prop:treshold converge}, $\nu_c(q,\lambda,\D)=\lambda^{1/(q-2)}\|W_q\|_1\to|\D|$ as $q\to\infty$; hence there is a sufficiently large $q$ such that $\nu\ge\nu_c(q,\lambda,\D)$, so that $S_{\nu,\lambda}(q)=\lambda^{1/(q-2)}\{\pm W_q\}$ by Theorem \ref{thm:phase transition}. Since $|\D|<\infty$ and $q\ge p$, orbital stability in $L^q$ yields orbital stability in $L^p$ of these two explicit steady states.
\begin{thm}\label{thm:stable wrt particular function}
    Let $p>1$, $\D$ be bounded and satisfy Definition \ref{def:weak_finite_volume_domain_assumption}, $\lambda>0$  and $\nu>|\D|$. There is $q=q(p,\lambda,\nu)\geq\{3,p\}$ such that the following holds: for any $\eps>0$ there exists $\delta>0$ such that for all $\xi_0\in C_c^{\infty}(\D)$ with $\|\xi_0\|_{1}\leq \nu$ and
    {
    \begin{align*}
        \min_{i=1,2} \|\xi_0-(-1)^i\lambda^{\frac{1}{q-2}}W_q\|_{q}\leq \delta,
    \end{align*}
    }
    then the solution $\xi(t)$ with initial data $\xi(0)=\xi_0$ of \eqref{eqn:vorticity equation} satisfies: for all $t\in [0,T_{\tt{lifespan}})$,
    \begin{align}
        \min_{i=1,2} \|\xi(t)-(-1)^i\lambda^{\frac{1}{q-2}}W_q\|_{p}\leq \eps, \label{eqn:stable wrt particular function}
    \end{align}
    where $T_{\text{lifespan}}$ denotes the lifespan of the solution to \eqref{eqn:vorticity equation} in \(\D\) with initial data \(\xi_0\).
\end{thm}
Appendix \ref{appendix:conter example} computes $\nu_c$ explicitly on the periodic finite strip and verifies $\nu_c\to|\D|$ there.

Before turning to the proofs, we comment on why the stability statement is not a consequence of its half-plane counterpart. On a domain $\D$ that is not flat, the impulse is not conserved, the problem is not invariant under scaling, and it is not invariant under horizontal translation. These three losses are the subject of the next subsection.

\subsection{Difficulties in Stability}
Each of the three losses invalidates one step of the half-plane proof. More precisely:

\subsubsection{Loss of impulse conservation} \label{sec:difficulty_impulse_not_conserved}
Most existing results generalizing the penalized energy structure in \cite{abe2022stability}, including but not limited to \cite{Abe2025StabilityOL}, \cite{abe2025existence}, \cite{choi2024stability}, \cite{abe2025stability} and the recent \cite{abe2026lamb},
combine two conserved quantities: the kinetic energy and the impulse, $\int_{\D}x_2\omega\,dx$. However, for a domain with a non-flat boundary the impulse is not conserved. Indeed,
\begin{align*}
	\frac{d}{dt} \int_{\D}x_2\omega \, dx = -\frac{1}{2} \int_{\partial \D} n_1 (\partial_n \psi)^2 \, ds_x,
\end{align*}
where $n=(n_1,n_2)$ is the unit outward normal vector on the boundary. 
Therefore, apart from the periodic strip, the impulse is not conserved in general.

In \cite{abe2026lamb} the same non-conservation of the weighted $L^1$-norm $\|x_2(\cdot)\|_{1}$ is met by restricting to a large region and bootstrapping, a device that relies on the conservation of the impulse and therefore does not carry over. We solve it by dropping the impulse constraint and bounding the weight. Since $\D\subseteq\R\times(0,H_0)$, one has $\|x_2\omega\|_1\le H_0\|\omega\|_1\le H_0\nu$, which is exactly the quantity entering the energy estimate of Proposition \ref{prop:propoties of I_nu}. Theorem \ref{thm:stable wrt minimizer} therefore carries no impulse constraint.


\subsubsection{Loss of spatial scaling}  \label{sec:difficulty_loss_scaling}
The domain $\D$ is not invariant under spatial scaling, so for any $c>0$ one has $G(cx,cy)\neq G(x,y)$ in general. The rescaled vorticity $\widehat\omega(x)=\omega(cx)$ defined on $c^{-1}\D=\left\{c^{-1}x:x\in \D \right\}$ yields no relation between $E[\widehat\omega|_{\D}]$ and $E[\omega]$. If we scale the domain along with the vorticity, the penalized energy of $c^{-1}\D$ is
\begin{align*}
    E^c_{p,\lambda}[\widehat\omega]  = c^{-4}E[\omega] - c^{-2}\frac{1}{p\lambda}\int_{\D}|\omega|^pdx,
\end{align*}
where we temporarily use $E^{c}$ and $G^c$ to represent the kinetic energy and the Green's function for $c^{-1}\D$. So comparing $E_{p,\lambda}^{c}[\widehat\omega]$ with $E_{p,\lambda}[\omega]$ forces $c^{-4}=c^{-2}$. This implies no rescaling with $c\ne1$ preserves the functional. What replaces scaling is an explicit trial function. In the proof of Proposition \ref{prop:propoties of I_nu} we test a particular trial function and thereby obtain the threshold $\lambda>\lambda_{\nu,p}$in  Definition \ref{def:threshold of lambda}.

\subsubsection{Loss of horizontal translation invariance.} The Green's function of $\D$ cannot be written as $G(x,y)=g(|x_1-y_1|,x_2,y_2)$ for some $g$, so the kinetic energy is not invariant under horizontal shifts. The rearrangement arguments available on the half-plane have no analogue here. What replaces them is a condition on $\D$ itself: \eqref{def:volume_condition} makes $E$ a bounded bilinear form on $L^p(\D)\times L^p(\D)$. A minimizing sequence $\{\omega_n\}$ is then $L^p$-bounded by Remark \ref{remark:uniformly bounded}, and its weak limit $\omega$ passes through the energy; Theorem \ref{thm:exists of minimizer} upgrades the convergence to strong $L^p$.

\subsection{The phase transition}
The question is when the $L^1$-norm constraint is strictly active. We say that the constraint is saturated if $\|\omega\|_1=\nu$ and slack if $\|\omega\|_1<\nu$, it is strictly active if it is saturated and the Lagrange multiplier $\gamma$ in \eqref{eqn:general structure of minimizer} is nonzero. For $p>2$, at the critical mass $\nu=\nu_c$ the constraint is saturated but $\gamma=0$. Theorem \ref{thm:phase transition} locates the transition, and its position is governed by two mechanisms, one in the exponent $p$ and another in the mass bound $\nu$.


\subsubsection{The critical exponent $p=2$}
The finite threshold of Theorem \ref{thm:phase transition} appears only for $p>2$. If $\gamma=0$, then \eqref{eqn:general structure of minimizer} gives $|\omega|^p=\lambda\psi\omega$, hence $\|\omega\|_p^p=2\lambda E[\omega]$ and
\begin{align*}
    I_{\nu,\lambda}=-E_{p,\lambda}[\omega]=\Big(-1+\frac{2}{p}\Big)E[\omega].
\end{align*}
For $p\le2$ this is nonnegative, because $E[\omega]>0$, which contradicts $I_{\nu,\lambda}<0$. Hence $\gamma\neq0$, and Lemma \ref{lem:gamma sign pre study} rules out $\|\omega\|_1<\nu$, so the constraint is saturated. For $p>2$ the sign is reversed and no contradiction arises. The penalty dominates at large amplitude, so $E_{p,\lambda}$ is bounded above on $L^p$ and the unconstrained minimizers are well defined. Theorem \ref{thm:phase transition} records the absence of a threshold by setting $\nu_c=\infty$ for $p\in(1,2]$.

\subsubsection{The threshold $\nu_c$}
For $p>2$ with $\D$ bounded, the unconstrained minimizers are the pair $\lambda^{\frac{1}{p-2}}\{\pm W_p\}$, where $W_p\geq 0$ on $\overline\D$ is the profile of Theorem \ref{thm:phase transition}. This $W_p$ is determined by $\D$ and $p$ alone and depends on neither $\lambda$ nor $\nu$. The pair $\lambda^{\frac{1}{p-2}}\{\pm W_p\}$ has $L^1$-mass exactly $\nu_c$. By the same theorem the constraint is strictly active exactly when $\nu<\nu_c$, and for $\nu\geq\nu_c$ one has $\gamma=0$ and $S_{\nu,\lambda}=\lambda^{\frac{1}{p-2}}\{\pm W_p\}$ (at $\nu=\nu_c$ the constraint is still saturated).

Consequently, once $\nu\geq\nu_c$ the reference set is the pair $\lambda^{\frac{1}{p-2}}\{\pm W_p\}$, and both stability statements reduce to the stability of these two explicit steady states: for $\eps$ sufficiently small, \eqref{eqn:stable result} reduces to the distance between $\xi(t)$ and one of the two functions $\pm\lambda^{\frac{1}{p-2}}W_p$, and \eqref{eqn:stable wrt particular function} to the distance between $\xi(t)$ and one of $\pm\lambda^{\frac{1}{q-2}}W_q$.

\subsubsection{Difficulties}
Three places in the proof use the extra hypotheses. The first is the collapse of the minimizer set to $\lambda^{\frac{1}{p-2}}\{\pm W_p\}$: it uses the uniqueness of the positive solution of the sublinear problem \eqref{eqn:comparison system}, which holds because $1/(p-1)\in(0,1)$ and $\D$ is bounded, see \cite{kajikiya2008comparison}. The second is the bound $\|\omega\|_1\lesssim_{|\D|}\|\omega\|_p$ used in the $p>2$ branch, which requires $|\D|<\infty$. The third is the absence of a dilation symmetry on $\D$, because of which $\lambda$ cannot be scaled away as on $\R^2_+$. This is the obstruction of Section \ref{sec:difficulty_loss_scaling}, seen here in the phase-transition proof.

\subsection{Related works}

\subsubsection{Remarks for vortex stability in the (half) plane}
Stability of planar vortices is classically deduced from Arnold's energy-Casimir criterion. A steady vorticity that is a strict extremum of the kinetic energy on its rearrangement class is nonlinearly stable \cite{arnold1966}. The results built on it carry a sign condition on the perturbation. For circular vortex patches stability is known only for nonnegative vorticity, and it is measured in $L^1$ \cite{sideris2009}. For radially symmetric monotone vorticities the perturbations are again assumed nonnegative \cite{choi2022radial}.

In the half-plane the reference family consists of the dipoles. Experiments and numerical simulations show vortex dipoles forming and persisting, which suggests a strong form of stability for them \cite{vanheijst1989,nielsen1997}. Their existence has been obtained by variational and desingularization methods \cite{norbury1975,smets2010}. Burton, Nussenzveig Lopes and Lopes Filho proved nonlinear stability for steady vortex pairs with prescribed impulse \cite{burton2013nonlinear}. The penalized-energy formulation and its extensions are surveyed in Subsection \ref{sec:penalized energy}, and all of them are set on a half-plane, a channel or a strip, so that a translation invariance is available. Quantitatively, Li, Song and Zhou bound the modulated error by $O(\delta)$ when its initial size is $\delta$ \cite{li2026}. More recently, Huang and Tong \cite{Huang2026ANV} gave a new variational approach to the Sadovskii Vortices.

Dynamically, for a nonnegative vorticity in the half-plane the center of vorticity moves to the right with speed bounded away from zero, while the support stays within $O((t\log t)^{1/3})$ of the boundary \cite{iftimie2003,iftimie2007}. What the plane and the half-plane share is that the domain supplies the conserved quantities which pin the profile down, the impulse for a traveling pair in the half-plane and the angular momentum for a rotating one in the plane. In the half-plane these quantities also leave the reference family invariant under horizontal translations, so stability there is understood modulo translation.

A general \textit{weak finite volume} domain need not supply either of these quantities. Its minimizers are nevertheless steady states (Lemma \ref{lem:minimizer is steady}), and no sign condition is imposed on the initial datum. Stability is measured by the $L^p$ distance to the reference set for every $p>1$.

\subsubsection{Remarks for vortex stability in bounded domains}
On a bounded domain the vorticity cannot escape to infinity, and several of the stability results quoted below do not require a sign condition. Marchioro and Pulvirenti observed this for stationary planar Euler flows \cite{marchioro1985}. Burton \cite{burton2005global} established
a variational stability criterion for steady vorticities that strictly maximize or minimize the kinetic
energy within their rearrangement class. More recently, in a finite channel, Wang and Wang
\cite{Wang2026} constructed a family of steady vortex patches. Wang \cite{wang2025disk} proved orbital stability, up to rotations, of a class of steady flows in a disk, including the truncated Lamb dipole. In the sequel, boundedness of $\D$ is used only for exponents larger than $2$, where it produces the threshold $\nu_c$ of Theorem \ref{thm:phase transition}.

\subsection{Organization of the paper.} 
The paper is organized as follows. Section \ref{sec:Preliminaries and the Minimization Problem} gives a sufficient condition for the volume condition (Section \ref{sec:A sufficient condition for the weak finite volume condition}) and gathers the a priori estimates and the structure of the minimizers (Proposition \ref{prop:estimate for kinetic energy} and \ref{prop:general structure}). Section \ref{sec:Existence of Minimizer and the Orbital Stability} proves the existence of a minimizer, through the general convergence theorem, Theorem \ref{thm:exists of minimizer}, and hence the orbital stability in Theorem \ref{thm:stable wrt minimizer}. Section \ref{sec:Phase Transition of Minimizer} treats the unconstrained problem and $\nu_c$ (Subsection \ref{sec:unconstrained}), the sign of the multiplier and the threshold (Theorem \ref{thm:gamma sign condition}), the monotonicity and continuity of $\nu\mapsto I_{\nu,\lambda}$ (Corollary \ref{cor:monotonicity} and Proposition \ref{prop:continuous of I_nu}), the proofs of Theorems \ref{thm:phase transition} and \ref{thm:stable wrt particular function} (Subsection \ref{sec:proofs}), and the asymptotics $\nu_c\to|\D|$ as $p\to\infty$ (Proposition \ref{prop:treshold converge}). Appendix \ref{appendix:conter example} computes $\nu_c$ explicitly on the periodic finite strip.

\subsection*{Acknowledgments} Both authors acknowledge support from Hong Kong RGC Grants CUHK--14304424 and CUHK--14301225.

\subsection*{AI Declarations}
During the preparation of this work, the authors used Gemini Pro for proofreading. All mathematical ideas are the authors' own; the authors independently verified and take full responsibility for all arguments and results in the paper.

\subsection*{Data Statement}
Data sharing is not applicable to this article as no datasets were generated or analyzed during the current study.

\section{Preliminaries and the Minimization Problem}\label{sec:Preliminaries and the Minimization Problem}

We begin with a sufficient condition for the weak finite volume condition, together with two examples of admissible domains, Section \ref{sec:A sufficient condition for the weak finite volume condition}. Then we establish the basic properties of the minimization problem. Thanks to the observation \eqref{ineq:comparison between green's function}, we derive several useful bounds for the kinetic energy and crossing terms. These are collected in Proposition \ref{prop:estimate for kinetic energy} and are analogous to those obtained in \cite{abe2022stability}. Next, we study the sign of $I_{\nu,\lambda}$. The proof of negativity differs from that in \cite{abe2022stability} due to the lack of scaling invariance; instead, we construct an explicit trial function supported on a finite measure subset of $\D$. See Proposition \ref{prop:propoties of I_nu} below. 

\subsection{A sufficient condition for the weak finite volume condition}\label{sec:A sufficient condition for the weak finite volume condition}
\begin{figure}[htbp]
    \centering
    \hspace{-1 cm}
    \includegraphics[width=0.8\linewidth]{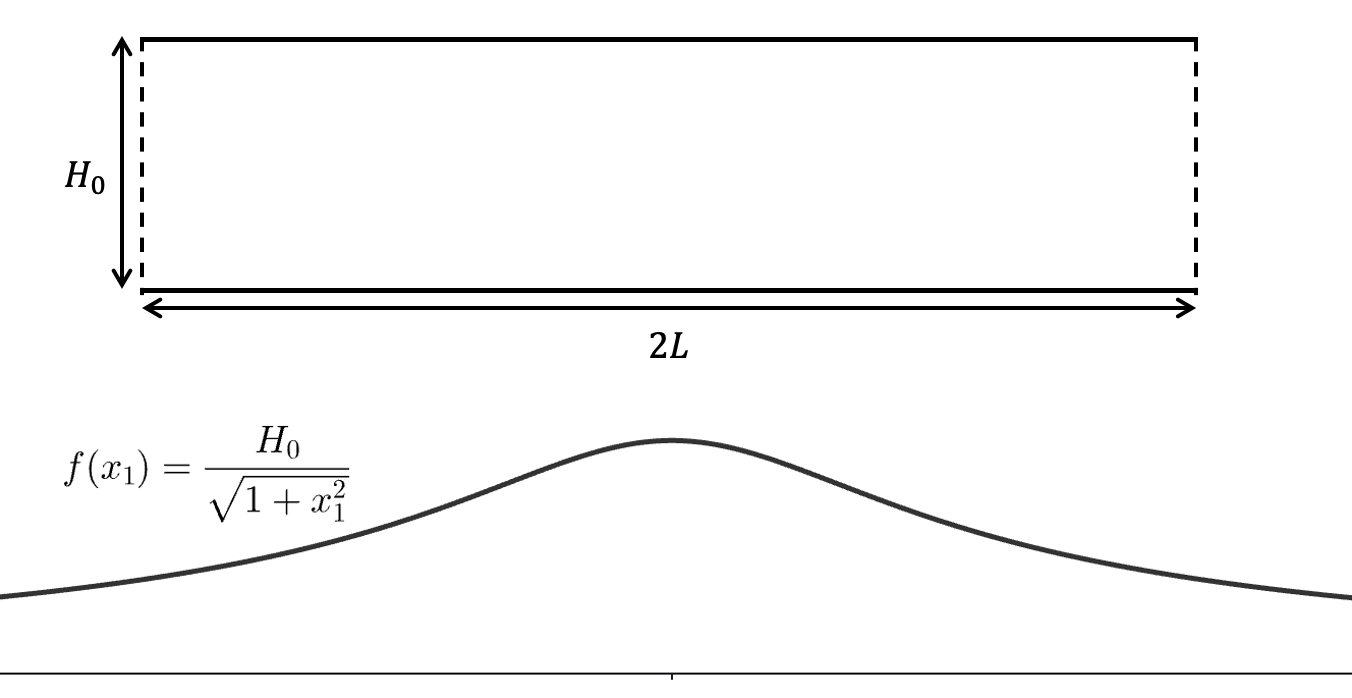}
    \vspace{0 cm}
    \caption{Two examples (Above: the periodic strip, Example \ref{ex:strip}; Below: the infinite volume domain, Example \ref{ex:infinite}).}
    \label{fig:Examples}
\end{figure}

In this subsection, we provide a sufficient condition for the class of Definition \ref{def:weak_finite_volume_domain_assumption}, and give two typical examples as shown in Figure \ref{fig:Examples}.
\begin{lem}\label{lem:reduce volume condition}
    If $\D\subseteq \S$ is simply connected with (piecewise) smooth boundary and 
    \begin{align*}
        \int_{\D}\sin(\frac{\pi}{H_0}x_2) \ dx <\infty,
    \end{align*}
    then $\D$ meets the conditions of Definition  \ref{def:weak_finite_volume_domain_assumption}.
\end{lem}
\begin{proof}
    The assumption automatically meets the second and third conditions of Definition  \ref{def:weak_finite_volume_domain_assumption}. For any $R>0$, we have 
    \begin{align*}
        \int_{|x-y|\leq R} G(x,y)^q \ dy & \leq \int_{|x-y|\leq R} G_{\S}(x,y)^q \ dy, \\
        & \leq C\int_{|x-y|\leq R} \ln\left(1+\frac{16H_0^2}{\pi^2}\sin(\frac{\pi}{H_0}x_2)|x-y|^{-2}\right)^q \ dy, \\
        & \leq C H_0^2\sin(\frac{\pi}{H_0}x_2) \int_0^\infty t^{-2}\ln(1+t)^q \ dt, \\
        & = C H_0^2 \Gamma(q+1)\zeta(q)\sin(\frac{\pi}{H_0}x_2),
    \end{align*}
    where $\Gamma$ denotes the Gamma function and $\zeta$ denotes the Riemann zeta function. Passing $R\to\infty$ gives the volume condition \eqref{def:volume_condition}.
    
\end{proof}
We now present two typical examples.
\begin{example}\label{ex:strip} 
The periodic finite strip $\D=(-L,L)\times (0,H_0)$ with $H_0,L>0$.
\end{example}
\begin{example}\label{ex:infinite} 
$\D=\{(x_1,x_2):x_1\in\R,\ 0<x_2<\frac{H_0}{\sqrt{1+x_1^2}}\}$, for which $|\D|=+\infty$.
\end{example}

\subsection{Green's function and a priori estimates}
\begin{prop}\label{prop:estimate for kinetic energy}
The following estimates hold for $\omega,\omega_i \in L^1 \cap L^p(\D)$ with $i=1,2$, provided that $x_2 \omega$ and $x_2 \omega_i$ are both in $L^1(\D)$, with a constant $C$ independent of $\omega$ and $\omega_i$:
    \begin{align}
        &\int_{\D}G(x,y)\left|\omega(y)\right|dy \leq C x_2^{\frac{p-1}{p}}\|\omega\|_{1}^{\frac{1}{2}}\|\omega\|_{p}^{\frac{1}{2}},\label{ineq:estimate of stream fct}\\
        &E[\omega]\leq C \|x_2\omega\|_{1}^{\frac{p-1}{p}}\|\omega\|_{1}^{\frac{1}{2}+\frac{1}{p} }\|\omega\|_{p}^{\frac{1}{2}},\label{ineq:estimate of kinetic energy}\\
        &\int_{\D}\int_{\D}G(x,y) \left| \omega_1(y)\omega_2(x)\right| dxdy \leq C \|\omega_1\|_{1}^{\frac{1}{2}}\|\omega_1\|_{p}^{\frac{1}{2}}\|x_2\omega_2\|_{1}^{\frac{p-1}{p}}\|\omega_2\|_{1}^{\frac{1}{p}},\label{ineq:estimate of energy crossing term}\\
        &|E[\omega_1]-E[\omega_2]|\leq C \|\omega_1-\omega_2\|_{1}^{\frac{1}{2}}\|\omega_1-\omega_2\|_{p}^{\frac{1}{2}}\|x_2(\omega_1+\omega_2)\|_{1}^{\frac{p-1}{p}}\|\omega_1+\omega_2\|_{1}^{\frac{1}{p}}, \label{ineq:estimate of energy difference} \\
        & \int_{\D}G(x,y)|\omega(y)|dy\leq C\|x_2 \omega\|_1^{\frac{2p-2}{3p-2}}\|\omega\|_{p}^{\frac{p}{3p-2}}. \label{ineq:sup estimate of stream fct}
    \end{align}
\end{prop}
{
\begin{proof}
    Using the inequality $0\leq G(x,y)\leq G_H(x,y)$, the estimate \eqref{ineq:sup estimate of stream fct} is obtained by Lemma 2.3 in \cite{abe2025existence}. This inequality also helps us to derive for any $q'>2$ the bound
    \begin{align*}
        \Bigg(\int_{\D}G(x,y)^{q'}dy\bigg)^{1/q'}\leq \Bigg(\int_{\R^2_+}G_H(x,y)^{q'}dy\Bigg)^{1/q'}\leq Cx_2^{2/q'}.
    \end{align*}
    Then all estimates \eqref{ineq:estimate of stream fct}-\eqref{ineq:estimate of energy difference} can be obtained along the strategy in Proposition 2.1 of \cite{abe2022stability}, i.e. 
    Let $\psi_1$ be the stream function \eqref{def:stream function} of $\omega_1$. For $q\in(1,2)$ and $\theta\in(0,1)$ with $1/q=\theta+(1-\theta)/p$, the Hölder's inequality with exponents $q$ and $q':=q/(q-1)>2$ give
    \begin{align*}
        \int_{\D}G(x,y)\left|\omega(y)\right|dy
        &\le \Big(\int_{\D}G(x,y)^{q'}dy\Big)^{1/q'}\|\omega\|_{q}
        \le Cx_2^{2/q'}\|\omega\|_{q} \le Cx_2^{2/q'}\|\omega\|_1^{\theta}\|\omega\|_p^{1-\theta}.
    \end{align*}
    Taking $\theta=\frac{1}{2}$, $q=\frac{2p}{p+1}$ and $q'=\frac{2p}{p-1}$, we obtain \eqref{ineq:estimate of stream fct}.
    Consequently, for any $\omega_2$,
    \begin{align*}
        \int_{\D}\int_{\D}G(x,y) \left| \omega_1(y)\omega_2(x)\right| dxdy&\le C\|\omega_1\|_1^{\frac12}\|\omega_1\|_p^{\frac12}\int_{\D}x_2^{\frac{p-1}{p}}|\omega_2(x)|dx \le C\|\omega_1\|_1^{\frac12}\|\omega_1\|_p^{\frac12}
           \|x_2\omega_2\|_1^{\frac{p-1}{p}}\|\omega_2\|_1^{\frac1p}.
    \end{align*}
    this is \eqref{ineq:estimate of energy crossing term}. The estimate
    \eqref{ineq:estimate of kinetic energy} follows from \eqref{ineq:estimate of energy crossing term} by taking $\omega_1=\omega_2=\omega$.
    For the difference, set $\tilde\omega=\omega_1-\omega_2$ and $\hat\omega=\omega_1+\omega_2$. Then
    \begin{align*}
        2(E[\omega_1]-E[\omega_2])=\int_{\D}\int_{\D}G(x,y)\tilde\omega(x)\hat\omega(y)\,dxdy.
    \end{align*}
    Applying \eqref{ineq:estimate of energy crossing term} to $\tilde\omega$ and $\hat\omega$ yields \eqref{ineq:estimate of energy difference}.
\end{proof}
}
These estimates, while elementary, are fundamental for the rest of the paper. They not only provide uniform bounds for general minimizing sequences (as will be seen in Remark \ref{remark:uniformly bounded}) but also serve as the workhorse for controlling error terms in convergence arguments, such as the proofs of Theorem \ref{thm:exists of minimizer} and \ref{thm:stable wrt minimizer}.

In what follows, we prove that the functional $E$ defined in \eqref{def:definition of kinetic energy and penalized functional} is indeed the kinetic energy; this will be the source of the conservation of the penalized energy over time in Theorem \ref{thm:stable wrt minimizer}.

\begin{prop}\label{prop:kinetic energy and stream function, and decay} Let $\omega\in L^1 \cap L^p(\D)$ satisfy $x_2\omega\in L^1(\D)$. The stream function \eqref{def:stream function} satisfies
\begin{align}
    E[\omega]=\frac{1}{2}\|\nabla\psi\|_2^2. \label{eqn:kinetic energy and stream fct}
\end{align}
In addition, if $\D$ is unbounded, then 
\begin{align}
    \psi \rightarrow 0, \tt{ as } |x_1|\rightarrow \infty. \label{eqn:decay of stream function}
\end{align}
\end{prop}
\begin{proof} 
First of all, for \eqref{eqn:kinetic energy and stream fct}: since $G$ is the Green's function for the Dirichlet problem, $\psi(x)=\int_{\D}G(x,y)\omega(y)dy$ belongs to $H^1_0(\D)$ and solves $-\Delta\psi=\omega$ in the weak sense; by \eqref{ineq:sup estimate of stream fct}, $\psi\in L^\infty(\D)$, so $\omega\psi\in L^1(\D)$. Testing the equation against $\psi$ gives $$\int_{\D}|\nabla\psi|^2dx=\int_{\D}\psi\omega\,dx=\int_{\D}\int_{\D}G(x,y)\omega(x)\omega(y)dxdy=2E[\omega],$$ which is \eqref{eqn:kinetic energy and stream fct}. As for \eqref{eqn:decay of stream function}, it can be concluded from the observation $0\leq|\psi|\leq \psi^H$ in $\D$ and $\psi^H\rightarrow 0$ as $|x|\rightarrow \infty$ (see Proposition 2.6 in \cite{abe2025existence}), where we use $\psi^H$ to denote
\begin{align*}
    \psi^H(x)=\int_{\R^2_+} G_H(x,y)|\omega(y)|dy.
\end{align*}

\end{proof}

\subsection{Properties of $I_{\nu,\lambda}$ and the structure of minimizers}

Next, we shall prove that $I_{\nu,\lambda}$ is negative for a suitable class of parameters $\lambda$.  In contrast to Lemma 2.3 in \cite{abe2022stability}, where $\tilde{I}_{\mu,\lambda}<0$ for all positive $\mu$ and $\lambda$, we can only prove the negativity for suitably large $\lambda$.
\begin{prop}\label{prop:propoties of I_nu} Recall the definition of $I_{\nu,\lambda}=I_{\nu,\lambda}(p)$ in \eqref{def:minimizing problem}. Let $p>1$; then
    \begin{align}
        & I_{0, \lambda}=0, && \text{ for any $\lambda>0$}, \label{eqn:I_0}\\
        & I_{\nu, \lambda}>-\infty, && \text{ for any } \nu\geq 0 \text{ and } \lambda>0 ,\label{eqn:I_nu is finite}\\
        & I_{\nu, \lambda}<0, && \text{ for any } \nu>0  \tt{ and } \lambda > \lambda_{\nu,p},\label{ineq:negativity of I_nu}
    \end{align}
    {where $\lambda_{\nu,p}$ is the threshold of Definition \ref{def:threshold of lambda}.}
\end{prop}
\begin{proof}
The property \eqref{eqn:I_0} is trivial since $K_0=\{0\}$. By \eqref{ineq:estimate of kinetic energy} and Young's inequality, for any $\omega\in K_\nu$,
\begin{align*}
    E_{p,\lambda}[\omega]&\leq C \|x_2\omega\|_{1}^{\frac{p-1}{p}}\|\omega\|_{1}^{\frac{p+2}{2p}}\|\omega\|_{p}^{\frac{1}{2}}-\frac{1}{p\lambda}\|\omega\|_{p}^p, \\
    &\leq C \left(\eps \|x_2\omega\|_{1}^{\frac{p-1}{p}}\|\omega\|_{1}^{\frac{p+2}{2p}}\right)^{r}+\frac{1}{s}\eps^{-s}\|\omega\|_{p}^{\frac{s}{2}}-\frac{1}{p\lambda} \|\omega\|_{p}^p,
\end{align*}
where $\frac{1}{r}+\frac{1}{s}=1$. Choose $s=2p$ and $\eps=(p\lambda)^{\frac{1}{2p}}$, 
then 
\begin{align*}
    E_{p,\lambda}[\omega] \leq C \lambda^{\frac{1}{2p-1}}\|x_2\omega\|_1^{\frac{2p-2}{2p-1}}\|\omega\|_1^{\frac{p+2}{2p-1}} \leq C \lambda^{\frac{1}{2p-1}}H_0^{\frac{2p-2}{2p-1}}\nu^{\frac{3p}{2p-1}}.
\end{align*}
Therefore,
\begin{align}
    I_{\nu,\lambda}=\inf_{\omega\in K_{\nu}}\big\{-E_{p,\lambda}[\omega ]\big\}\geq - C \lambda^{\frac{1}{2p-1}}H_0^{\frac{2p-2}{2p-1}}\nu^{\frac{3p}{2p-1}}>-\infty. \label{ineq:lower bound of I_nu}
\end{align}
This verifies \eqref{eqn:I_nu is finite}. Finally, we show \eqref{ineq:negativity of I_nu}. For any $\lambda>\lambda_{\nu,p}$, there exists $0<|\Sigma|<\infty$, $\Sigma\subseteq \D$ and $c_0\in(0,\nu/|\Sigma|]$ such that 
\begin{align*}
    \lambda>\frac{2}{p}c_0^{p-2}|\Sigma|\left(\int_{\Sigma}\int_{\Sigma} G(x,y) \ dxdy \right)^{-1}.
\end{align*}
Therefore, it is possible to define
\begin{align*}
    \omega_0=c_0 \textbf{1}_{\Sigma} \in K_{\nu},
\end{align*}
and 
\begin{align*}
    E_{p,\lambda}[\omega_0]&= \frac{1}{2}c_0^2\int_{\Sigma}\int_{\Sigma}G(x,y)dxdy-\frac{1}{p\lambda}c_0^p |\Sigma|\\
    &=\frac{1}{2}c_0^2\Big(\int_{\Sigma}\int_{\Sigma}G(x,y)dxdy-\frac{2}{p\lambda}c_0^{p-2}|\Sigma|\Big)
    >0,
\end{align*}
where the last inequality follows thanks to the choice of $\lambda$.
    
\end{proof} 

\begin{remark}[Minimizing Sequence is $L^p$ Bounded]\label{remark:uniformly bounded}
Any minimizing sequence $\{\omega_n\}$ satisfying $\omega_n\in K_{\nu}$ for all $n$ and $-E_{p,\lambda}[\omega_n]\rightarrow I_{\nu,\lambda}$ with $\nu, \lambda$ satisfying {$I_{\nu,\lambda}\leq 0$} is uniformly bounded in $L^p$. Indeed, by \eqref{ineq:estimate of kinetic energy} and Young’s inequality, for arbitrary $\epsilon >0 $ and $\omega\in K_\nu$,
\begin{align*}
    \frac{1}{p\lambda}\|\omega\|_{p}^p + E_{p,\lambda}[\omega]=E[\omega]\leq C \left(\eps \|x_2\omega\|_{1}^{\frac{p-1}{p}}\|\omega\|_{1}^{\frac{p+2}{2p}}\right)^{r} +\frac{1}{s}\eps^{-s}\|\omega\|_{p}^{\frac{s}{2}} ,
\end{align*}
where $\frac{1}{r}+\frac{1}{s}=1$. Choose $s=2p$ and $\eps=(2\lambda)^{\frac{1}{2p}}$, then 
\begin{align*}
    \|\omega\|_{p}^p\leq C \lambda^{\frac{2p}{2p-1}}H_0^{\frac{2p-2}{2p-1}}\nu^{\frac{3p}{2p-1}}-\frac{4}{3}p\lambda E_{p,\lambda}[\omega].
\end{align*}
Since $I_{\nu,\lambda}\leq0$, the minimizing sequence satisfies 
\begin{align}
    \limsup_{n\rightarrow +\infty}\|\omega_n\|_{p}\leq C \lambda^{\frac{2}{2p-1}}H_0^{\frac{2p-2}{2p^2-p}}\nu^{\frac{3}{2p-1}}. \label{ineq:minimizing sequence uniformly bounded}
\end{align}
In particular, if $\omega$ is a minimizer, then 
\begin{align}
    \|\omega\|_{p}\leq C \lambda^{\frac{2}{2p-1}}H_0^{\frac{2p-2}{2p^2-p}}\nu^{\frac{3}{2p-1}}. \label{ineq:uniformly bounded}
\end{align}
\end{remark}

\begin{prop}[General structure of minimizers]
\label{prop:general structure}
Let $p>1$, $\nu>0$, {$I_{\nu,\lambda}<0$}. Each minimizer $\omega \in S_{\nu,\lambda}$ does not change sign, and
\begin{align}
\label{eqn:general structure of minimizer}
|\omega|^{p-2}\omega = \lambda(\psi - \gamma ), \tt{ on } \{\omega\neq 0\}, && 
\psi (x) = \int_{\D}G(x,y)\omega (y)\mathrm{d}y,
\end{align}
for some constant $\gamma \in \R$, uniquely determined by $\omega$. In addition, on $\{\omega=0\}$, if $\omega\ge0$, then $\psi\le\gamma$, and otherwise $\psi\ge\gamma$.
\end{prop}
\begin{proof}
The proof follows from a standard argument, e.g., \cite{friedman1982variational, friedman1981vortex} for vortex rings, and is a direct consequence of Proposition 2.5 in \cite{abe2022stability} but without the limitation on impulse.

First of all, since $G>0$ in $\D$, the sign condition of minimizer comes from: $E_{p,\lambda}[|\omega|]\geq E_{p,\lambda}[\omega]$ for any $\omega\in K_{\nu}$, and equality holds if and only if $\omega$ does not change sign in $\D$. 

Without loss of generality, we assume $\omega \geq 0$. Take an arbitrary nonnegative minimizer $\omega \in S_{\nu,\lambda}$. Since $I_{\nu,\lambda}< 0$, the minimizer $\omega\not\equiv 0$. Since $\omega\geq 0$, there exists a $\delta_{0} > 0$ such that 
$$|\{x\in \D \mid \omega \geq \delta_{0}\}| > 0.$$
Fix a compactly supported $h_{1}\in L^{\infty}(\D)$ such that $\spt h_{1}\subset \{|\omega| \geq \delta_{0}\}$ and
\begin{align*}
    \int_{\D}h_{1}(x)\mathrm{d}x = 1.
\end{align*}

For any $\delta \in (0, \delta_{0})$ and compactly supported $h \in L^{\infty}(\D)$ such that $h \geq 0$ on $\{0 \leq \omega \leq \delta \}$, define
\begin{align*}
    \eta = h - \left(\int_{\D}h \ dx\right)h_{1},
\end{align*}
so that $\int \eta \ dx = 0$. For sufficiently small $\eps>0$, $\omega+\epsilon\eta\geq \delta-\epsilon\|\eta\|_{\infty}\geq 0$ on $\{\omega > \delta \}$. Since $\eta = h\geq 0$ on $\{0\leq \omega\leq \delta\}$, we also have $\omega+\epsilon\eta\geq 0 $ on $\{0\leq \omega\leq \delta\}$. Hence $\omega+\epsilon\eta\in K_\nu$ for small $\eps>0$. Since $\omega$ is a minimizer of \eqref{def:minimizing problem},
\begin{align*}
    0\geq & \frac{d}{d\eps}\Bigg|_{\eps=0}E_{p,\lambda}[\omega+\eps\eta] = \int_{\D}\left(\psi-\frac{1}{\lambda}\omega^{p-1}\right)\eta, \\
    = & \int_{\D}\left(\psi-\frac{1}{\lambda}\omega^{p-1}\right)\left(h - \left(\int_{\D}h\mathrm{d}x\right)h_{1}\right), \\
    = & \int_{\D}\left(\psi-\gamma-\frac{1}{\lambda}\omega^{p-1}\right)h = \int_{\omega>\delta}+\int_{0\leq \omega \leq \delta}\left( \Psi-\frac{1}{\lambda}\omega^{p-1} \right)h,
\end{align*}
where we use $\Psi=\psi-\gamma$ and
\begin{align*}
    \gamma=\int_{\D}\left(\psi-\frac{1}{\lambda}\omega^{p-1}\right)h_1 dx.
\end{align*}

Since $h \in L^{\infty}(\D)$ is an arbitrary function satisfying $h \geq 0$ on $\{0 \leq \omega \leq \delta\}$, 
\begin{align}
    \left\{\begin{aligned}
        \Psi - \frac{1}{\lambda}\omega^{p-1} & = 0 \quad \text{on } \{\omega > \delta\}, \\
        \Psi -  \frac{1}{\lambda}\omega^{p-1} & \leq 0 \quad \text{on } \{ 0 \leq \omega \leq  \delta\}. 
    \end{aligned}\right.
    \label{eqn:Psi and omega with para delta without L1}
\end{align}

Since $\delta>0$ is arbitrary, sending $\delta \rightarrow 0$ implies
\begin{align}
    \left\{\begin{aligned}
    \Psi - \frac{1}{\lambda}\omega^{p-1} & = 0 \quad \text{on } \{\omega > 0\}, \\
    \Psi & \leq 0 \quad \text{on } \{ \omega =0\}.
    \end{aligned}\right.
    \label{eqn:Psi and omega passing delta to 0 without L1}
\end{align}

Thus $\omega^{p-1} = \lambda(\psi -\gamma  )_+$. To show the uniqueness, suppose there exists some $\gamma_*$ such that $\omega^{p-1} = \lambda(\psi - \gamma_*)_+$; then $\Psi_*=\psi- \gamma_*$ satisfies \eqref{eqn:Psi and omega with para delta without L1} for $\delta\in (0,\delta_0)$. Hence
\begin{align*}
    0\geq \int(\Psi_*-\frac{1}{\lambda}\omega^{p-1}) h dx = \int_{\D}\left(\psi-\gamma_*-\frac{1}{\lambda}\omega^{p-1}\right)h,
\end{align*}
for compactly supported $h \in L^{\infty}(\D)$ such that $h \geq 0$ on $\{0 \leq \omega \leq \delta \}$. By taking $h=\pm h_1$, we have 
\begin{align*}
    \gamma_*=\int_{\D}\left(\psi-\frac{1}{\lambda}\omega^{p-1}\right)h_1=\gamma.
\end{align*}
The uniqueness is obtained. 

If $\omega\le0$, use previous results for $-\omega$, which is a nonnegative minimizer. In this case, define $\gamma(\omega)=-\gamma(-\omega)$; then, using 
\begin{align*}
    \psi(x)=\int_{\D}G(x,y)\omega(y) \ dy = - \int_{\D}G(x,y)(-\omega(y)) \ dy,
\end{align*}
we have $|\omega|^{p-2}\omega=\lambda(\psi-\gamma)$ and $\psi\ge\gamma$ on $\{\omega=0\}$.

\end{proof}

Proposition \ref{prop:general structure} says more than the sign of a minimizer. On $\{\omega\neq0\}$ it writes the vorticity as a function of the stream function, $\omega=(\lambda(\psi-\gamma))_+^{\frac{1}{p-1}}$, and on $\{\omega=0\}$ it determines the sign of $\psi-\gamma$. This is the classical shape of a steady state of \eqref{eqn:vorticity equation}, which is the pointwise relation to the weak formulation of $u\cdot\nabla\omega=0$.

\begin{lem}\label{lem:minimizer is steady}
    Let $p>1$, $\nu>0$ and { $I_{\nu,\lambda}<0$}. Every minimizer $\omega\in S_{\nu,\lambda}$ is a steady solution of \eqref{eqn:vorticity equation}, that is,
    \begin{align*}
        u\cdot\nabla\omega=0 \quad \tt{ in } \D , \qquad u=-\nabla^{\perp}\psi ,
    \end{align*}
    where $\psi$ is the stream function \eqref{def:stream function}.
\end{lem}
{
\begin{proof}
    By \eqref{eqn:general structure of minimizer} every minimizer has a constant sign; assume $\omega\ge0$, the case $\omega\le0$ being obtained by applying the argument to $-\omega$ (for which $u$ is replaced by $-u$). By \eqref{eqn:general structure of minimizer}, we define $g:\R\to \R$ such that
    \begin{align*}
        g(s):=\big(\lambda(s-\gamma)\big)_+^{\frac{1}{p-1}} \quad s\in\R,
    \end{align*}
    so that $\omega=g(\psi)$ on $\D$ by \eqref{eqn:general structure of minimizer}. 
    Set 
    \[
        F(s):=\int_0^s g(\tau)\,d\tau .
    \]
    By \eqref{ineq:sup estimate of stream fct}, $\psi\in L^\infty(\D)$, hence $g(\psi(\D))$ is bounded. Thus $F\in C^1(\mathbb{R})$ with $F'=g$. Since $\psi\in H^1_0(\D)$, the chain rule gives $F(\psi)\in W^{1,2}(\D)$ with
    \[
        \nabla\big(F(\psi)\big)=g(\psi)\nabla\psi\quad\text{a.e. in }\D .
    \]
    Since $u=-\nabla^\perp\psi$,
    \[
        \omega\,u=g(\psi)u=-g(\psi)\nabla^\perp\psi=-\nabla^\perp\big(F(\psi)\big).
    \]
    Thus, for every $\varphi\in C_c^\infty(\D)$, integration by parts and $\partial_1\partial_2\varphi=\partial_2\partial_1\varphi$ give
    \[
        \int_{\D}\omega\,u\cdot\nabla\varphi\,dx
        =-\int_{\D}\nabla^\perp\big(F(\psi)\big)\cdot\nabla\varphi\,dx=0.
    \]
    Hence $u\cdot\nabla\omega=0$ in the sense of distributions.
\end{proof}
}

\begin{remark}\label{remark:Linfty bound for minimizers}
    Let $p>1$, $\nu>0$ and { $I_{\nu,\lambda}<0$}. By \eqref{ineq:sup estimate of stream fct} the stream function of any $\omega\in S_{\nu,\lambda}$ is bounded, and then \eqref{eqn:general structure of minimizer} yields
    \begin{align*}
        \|\omega\|_\infty \leq \big(\lambda\,\|(\psi-\gamma)_+\|_\infty\big)^{\frac{1}{p-1}} \leq \big(\lambda(\|\psi\|_\infty+|\gamma|)\big)^{\frac{1}{p-1}} < \infty .
    \end{align*}
    In particular every minimizer is a bounded vorticity. 
\end{remark}
\begin{remark}
    The identity $u\cdot\nabla\omega=0$ states precisely that $\partial_t\omega=0$. Consequently, if the initial datum in equation \eqref{eqn:vorticity equation} is chosen to be an element in $S_{\nu,\lambda}$, then it does not evolve in time and is stable; hence it yields a solution existing for all $t\in\mathbb{R}$.
\end{remark}

\section{Existence of Minimizer and the Orbital Stability}\label{sec:Existence of Minimizer and the Orbital Stability}

With the preliminary estimates and the negativity of $I_{\nu,\lambda}$ established, the next step is to prove that a general minimizing sequence actually converges to a minimizer (Theorem \ref{thm:exists of minimizer}) and hence its orbital stability (Theorem \ref{thm:stable wrt minimizer}). 

\subsection{A General Convergence Theorem and Existence of Minimizer}

To establish the existence of a minimizer, a key step is to construct an $L^p$-weakly convergent minimizing sequence and then show that its weak limit is indeed a minimizer. Thanks to the observation in Remark \ref{remark:uniformly bounded}, such an $L^p$-weakly convergent minimizing sequence is easy to choose, and the volume condition \eqref{def:volume_condition} guarantees that the kinetic energy is continuous with respect to weak convergence in $L^p$. This allows us to complete the proof of Theorem \ref{thm:exists of minimizer} below.

\begin{thm}\label{thm:exists of minimizer}
    Let $p>1, \nu>0$, and { $I_{\nu,\lambda}<0$}. For any minimizing sequence $\{\omega_n\}$ satisfying $\omega_n\in K_{\nu}$ and $-E_{p,\lambda}[\omega_n] \rightarrow I_{\nu,\lambda}$, there exists a subsequence, still denoted by $\{\omega_n\}$, and an $\omega\in K_{\nu}$ such that $\omega_n\rightarrow\omega$ strongly in $L^p(\mathcal{D})$. In particular $\omega\in S_{\nu,\lambda}$ and hence $S_{\nu,\lambda}\neq \emptyset$.
\end{thm}
\begin{proof}
Let $\{\omega_n\}$ be a minimizing sequence such that $\omega_n\in K_{\nu}$ and $-E_{p,\lambda}[\omega_n] \rightarrow I_{\nu,\lambda}$ as $n\rightarrow+\infty$. By \eqref{ineq:minimizing sequence uniformly bounded}, $\{\omega_n\}$ is uniformly bounded in $L^p$, so there exists a subsequence, still denoted by $\{\omega_n\}$, such that $\omega_n\rightharpoonup\omega$ in $L^p$ for some $\omega$. Next, we prove that $\omega$ is a minimizer of $I_{\nu,\lambda}=\inf_{\omega\in K_{\nu}}\{-E_{p,\lambda}[\omega]\}$ in several steps. 

\underline{\textit{Step 1:}} $\omega\in K_{\nu}$.

For any $R>0$, since $B(0,R)\cap \mathcal{D}$ has finite measure, one has $\sgn(\omega)\textbf{1}_{B(0,R)}\in L^q$ for $1/p+1/q=1$. By weak convergence, 
\begin{align*}
    \int_{B(0,R)\cap \mathcal{D}}\omega \sgn(\omega) \ dx= & \lim_{n\rightarrow\infty}\int_{B(0,R)\cap \mathcal{D}}\omega_n \sgn(\omega) \ dx, \\
    \leq & \lim_{n\rightarrow\infty}\int_{B(0,R)\cap \mathcal{D}}|\omega_n| \ dx \leq  \nu.
\end{align*}
By the Monotone Convergence Theorem, 
$$\int_{\mathcal{D}}|\omega| \ dx=\lim_{R\rightarrow\infty}\int_{B(0,R)\cap \mathcal{D}}\omega \sgn(\omega) \ dx\leq \nu.$$
Therefore, $\omega \in K_{\nu}$.

\underline{\textit{Step 2:}} Convergence of the kinetic energy.

Since $\omega_n\rightharpoonup\omega$ in $L^p$, $\omega_n(x)\omega_n(y)\rightharpoonup\omega(x)\omega(y)$ in $L^p(\D\times \D)$, 
{which follows from the definition of weak convergence and the density of tensor-product test functions.}
Recalling the finite volume condition \eqref{def:volume_condition}, we have
\begin{align*}
    E[\omega_n] = & \frac{1}{2}\int_{\D}\int_{\D}G(x,y)\omega_n(x)\omega_n(y) \ dxdy, \\
    & \longrightarrow \frac{1}{2}\int_{\D}\int_{\D}G(x,y)\omega(x)\omega(y) \ dxdy = E[\omega].
\end{align*}

\underline{\textit{Step 3:}} Strong convergence and conclude the proof.

Combining Step 1 with Step 2, 
\begin{align}
    -I_{\nu,\lambda}=\lim_{n\rightarrow\infty}E_{p,\lambda}[\omega_n]\leq \lim_{n\rightarrow\infty}E[\omega_n]-\frac{1}{p\lambda}\liminf_{n\rightarrow\infty}\|\omega_n\|_{p}^p \leq E_{p,\lambda}[\omega]\leq -I_{\nu,\lambda}, \label{eqn:conclusion of claim 1}
\end{align}
where the second inequality comes from $\omega_n\rightharpoonup\omega$ in $L^p$ and $E[\omega_n] \to E[\omega]$. Thus 
\begin{align*}
    -E_{p,\lambda}[\omega] = I_{\nu,\lambda}, && \|\omega\|_{p}=\lim_{n\rightarrow\infty}\|\omega_n\|_{p},
\end{align*}
the former shows $\omega$ is a minimizer of $I_{\nu,\lambda}=\inf_{\omega\in K_{\nu}}\{-E_{p,\lambda}[\omega]\}$ in $K_{\nu}$, the latter shows that $\omega_n$ converges to $\omega$ strongly in $L^p$. 

\end{proof} 

\subsection{Orbital Stability with respect to minimizer}

Having established the existence of minimizers and a general convergence theorem, we now turn to their orbital stability with $C_c^{\infty}(\D)$ initial data. Using the strong convergence shown in Theorem \ref{thm:exists of minimizer}, we can show that the set of minimizers is orbitally stable in the sense that any flow starting close to a minimizer will remain close to the set of minimizers during its lifespan. The proof here is the same as that of \cite[Theorem 1.4]{abe2022stability}, but for completeness, we present it below.
\begin{proof}[Proof of Theorem \ref{thm:stable wrt minimizer}]
Suppose that \eqref{eqn:stable result} is false. Then there exists $\epsilon_0>0$, a sequence of smooth compactly supported functions $\{\xi_{0,n}\}\subseteq C_c^\infty(\mathcal{D}),  ~ \|\xi_{0,n}\|_1\leq \nu $ and $t_n$ in the lifespan of the solution $\xi_n$ based on the initial data $\xi_{0,n}$ such that
\begin{align*}
    \inf_{\omega\in S_{\nu,\lambda}}\Big\{ \|\xi_{0,n}-\omega\|_{p}\Big\} \leq 1/n, \tt{ and } \inf_{\omega\in S_{\nu,\lambda}}\Big\{ \|\xi_n(t_n)-\omega\|_{p}\Big\} > \epsilon_0.
\end{align*}
We write $\xi_n=\xi_n(t_n)$ by suppressing $t_n$. Let $\omega_n\in S_{\nu,\lambda}$ such that $\|\xi_{0,n}-\omega_n\|_{p}\leq \frac{2}{n}$. By \eqref{ineq:minimizing sequence uniformly bounded} and $\|\xi_{0,n}\|_p\le\|\omega_n\|_p+\frac{2}{n}$, we see that \eqref{ineq:minimizing sequence uniformly bounded} controls $\|\xi_{0,n}\|_p$ as well. Using \eqref{ineq:estimate of energy difference} and \eqref{ineq:uniformly bounded},
\begin{align*}
    | E_{p,\lambda}[\xi_{0,n}] + & I_{\nu,\lambda} | = | E_{p,\lambda}[\xi_{0,n}]-E_{p,\lambda}[\omega_n] |, \\
    \leq & C \|\xi_{0,n}-\omega_n\|_{1}^{\frac{1}{2}}\|\xi_{0,n}-\omega_n\|_{p}^{\frac{1}{2}}\|x_2(\xi_{0,n}+\omega_n)\|_{1}^{\frac{p-1}{p}}\|\xi_{0,n}+\omega_n\|_{1}^{\frac{1}{p}} \\
    & + \frac{1}{\lambda}\|\xi_{0,n}-\omega_n\|_{p}(\|\xi_{0,n}\|_{p}^{p-1}+\|\omega_n\|_{p}^{p-1}), \\
    \leq & CH_0^{\frac{p-1}{p}}\|\xi_{0,n}-\omega_n\|_{1}^{\frac{1}{2}}\|\xi_{0,n}-\omega_n\|_{p}^{\frac{1}{2}}\|\xi_{0,n}+\omega_n\|_{1} \\
    & + \frac{1}{\lambda}\|\xi_{0,n}-\omega_n\|_{p}(\|\xi_{0,n}\|_{p}^{p-1}+\|\omega_n\|_{p}^{p-1}), \\
    \leq & CH_0^{\frac{p-1}{p}}\nu^{\frac{3}{2}}\|\xi_{0,n}-\omega_n\|_{p}^{\frac{1}{2}} +\frac{C}{\lambda}\lambda^{\frac{2p-2}{2p-1}}H_0^{\frac{2(p-1)^2}{2p^2-p}}\nu^{\frac{3p-3}{2p-1}}\|\xi_{0,n}-\omega_n\|_{p},\\
    & \longrightarrow 0.
\end{align*}
Thus $\{\xi_{0,n}\}$ is a minimizing sequence such that $\xi_{0,n}\in K_{\nu}$ and $-E_{p,\lambda}[\xi_{0,n}] \rightarrow I_{\nu,\lambda} $ as $n\rightarrow\infty$. 

Since the vorticity equation \eqref{eqn:vorticity equation} is transported along particle trajectories, $\|\xi_n\|_{p}=\|\xi_{0,n}\|_{p}$. Meanwhile, since the kinetic energy is conserved in time, $E_{p,\lambda}[\xi_{0,n}]=E_{p,\lambda}[\xi_{n}]$ for any $n$. Hence $\{\xi_{n}\}$ is a minimizing sequence such that $\xi_{n}\in K_{\nu}$ and $-E_{p,\lambda}[\xi_{n}] \rightarrow I_{\nu,\lambda} $ as $n\rightarrow\infty$. By Theorem \ref{thm:exists of minimizer}, choosing a subsequence still denoted by $\{\xi_{n}\}$, there exists $\xi\in S_{\nu,\lambda}$ such that $\xi_n\rightarrow\xi$ in $L^p(\D)$. Sending $n\rightarrow\infty$,
\begin{align*}
    0=&\inf_{\omega\in S_{\nu,\lambda}}\Big\{ \|\xi-\omega\|_{p} \Big\}
    =\inf_{\omega\in S_{\nu,\lambda}}\Big\{ \lim_{n\rightarrow\infty}\Big( \|\xi_{n}-\omega\|_{p}\Big) \Big\}
    \geq\liminf_{n\rightarrow\infty}\Big(\inf_{\omega\in S_{\nu,\lambda}}\Big\{ \|\xi_{n}-\omega\|_{p}\Big\} \Big)
    \geq\epsilon_0.
\end{align*}
This is a contradiction.
\end{proof}

\section{Phase Transition of Minimizer}\label{sec:Phase Transition of Minimizer}

Section \ref{sec:Existence of Minimizer and the Orbital Stability} left the reference set $S_{\nu,\lambda}$ as an abstract object—nonempty and orbitally stable in $L^p$, but of unknown structure. The present section investigates its size relative to the mass bound.

\subsection{The unconstrained problem and $\nu_c$}\label{sec:unconstrained}

We begin by studying the general relationship between $\gamma$ and whether the $L^1$-bound constraint is aturated. If a minimizer does not exhaust the whole mass, then the $L^1$-bound constraint is slack, so that the Lagrange multiplier satisfies $\gamma=0$; otherwise, $\gamma$ may be nonzero.

\begin{lem}\label{lem:gamma sign pre study}
    Let $p>1$, $\nu>0$, { and $I_{\nu,\lambda}<0$}. Let $\omega\in S_{\nu,\lambda}$, then
    \begin{enumerate}[label=\textup{(\roman*)}]
        \item if $\|\omega\|_{1}<\nu$, then $\gamma=0$;
        \item if $\|\omega\|_{1}=\nu$, then $\gamma\geq0$ when $\omega\geq0$, and $\gamma\leq0$ when $\omega\leq0$.
    \end{enumerate}
\end{lem}
\begin{proof}
Let $m=\|\omega\|_1 \leq \nu$; without loss of generality, we assume $\omega \geq 0$. Note that
\begin{align}
\begin{aligned}
    \|\omega\|_{p}^p = & \int_{\spt \omega} \omega^{p-1}\omega \ dx = \lambda \int_{\spt \omega} (\psi-\gamma)\omega \ dx = \lambda \int_{\D} (\psi-\gamma)\omega \ dx, \\
    = & \lambda \int_{\D} \psi \omega \ dx - \lambda \gamma m = \lambda (2E[\omega]-\gamma m).
\end{aligned}\label{eqn:minimizer Lp norm rewrite}
\end{align}
For $0<t\leq\frac{\nu}{m}$ one has $t\omega\in K_{\nu}$, hence
\begin{align*}
    J(t):=E_{p,\lambda}[t\omega]=t^2E[\omega]-\frac{t^p}{p\lambda}\|\omega\|_{p}^p\leq E_{p,\lambda}[\omega]=J(1),
\end{align*}
i.e. $J$ attains its maximum on $(0,\nu/m]$ at $t=1$. Note that 
\begin{align*}
    J'(1)=2E[\omega]-\frac{1}{\lambda}\|\omega\|_{p}^p  = 2E[\omega]-\frac{\lambda}{\lambda}(2E[\omega]-\gamma m)  = \gamma m.
\end{align*}

If $m<\nu$, then $1<\frac{\nu}{m}$. Hence
\begin{align*}
    \gamma m =J'(1)=0.
\end{align*}
Since $\omega\not\equiv0$, then $m\neq 0$, so that $\gamma=0$. When $m=\nu$, $t=1$ is the right endpoint and $J'(1)\geq0$, so $\gamma m\geq0$ and hence $\gamma\geq0$. As for those $\omega\leq 0$, this lemma can be concluded by considering $-\omega$.

\end{proof}

Lemma \ref{lem:gamma sign pre study} is a one-way implication: it asserts that $\|\omega\|_1<\nu$ forces $\gamma(\omega)=0$, but it does not give a full picture of the converse. In particular, $\gamma=0$ does not mean that the constraint is slack: for $p>2$ and $\nu=\nu_c$ one has $\|\omega\|_1=\nu$ and $\gamma=0$. For $p\in(1,2]$ and $I_{\nu,\lambda}<0$, the constraint is always saturated and $\gamma$ is never zero; for $p>2$, the conclusion depends on the value of $\nu$ (Theorem \ref{thm:gamma sign condition}).


\begin{thm}\label{thm:gamma sign condition}
    Let $p>1$, $\nu>0$ and {$I_{\nu,\lambda}<0$}, and let $\nu_c=\nu_c(p,\lambda,\D)$ be as in Theorem \ref{thm:phase transition}. Assume one of the following holds,
    \begin{enumerate}[label=\ref{thm:gamma sign condition}.\arabic*.]
        \item\label{thm:gamma sign condition 1} $p\in(1,2]$;
        \item\label{thm:gamma sign condition 2} $p>2$ and $\D$ is bounded.
    \end{enumerate}
    Then $\nu\geq \nu_c$ if and only if $\gamma=0$, where $\gamma=\gamma(\omega)$ is the constant obtained in the structural analysis \eqref{eqn:general structure of minimizer}. Moreover, $\|\omega\|_{1}=\min\{\nu,\nu_c\}, \ \forall \ \omega \in S_{\nu,\lambda}.$
\end{thm}
\begin{proof}[Proof of the Case \ref{thm:gamma sign condition 1}]
Let $\omega\in S_{\nu,\lambda}$ and suppose $\gamma=0$, where $\gamma=\gamma(\omega)$ is given in Proposition \ref{prop:general structure}; then the identity \eqref{eqn:minimizer Lp norm rewrite} implies $\|\omega\|_{p}^p = 2\lambda E[\omega]$. Recall $p\in (1,2]$; since $E[\omega]>0$, we have
$$I_{\nu,\lambda}=-E_{p,\lambda}[\omega]=E[\omega](-1+\frac{2}{p})\geq 0.$$ 
This contradicts $I_{\nu,\lambda}<0$. Hence $\gamma\neq 0$. 

Moreover, since $\gamma\neq0$, part (i) of Lemma \ref{lem:gamma sign pre study} rules out $\|\omega\|_{1}<\nu$, hence $\|\omega\|_{1}=\nu=\min\{\nu_c,\nu\}$. 

\end{proof}
\begin{proof}[Proof of the Case \ref{thm:gamma sign condition 2}]
Suppose $p>2$ and $\D$ is bounded.

\textit{\underline{Step 1: The unconstrained problem.}} 
Denote
\begin{align}
    K_{\infty}:=\bigcup_{\nu>0}K_{\nu}=L^p(\D), \qquad I_{\infty,\lambda}:=\inf_{\omega\in K_{\infty}}\{-E_{p,\lambda}[\omega]\}, \label{def:unconstrained problem}
\end{align}
and let $S_{\infty,\lambda}$ be the corresponding set of minimizers. By estimates \eqref{ineq:estimate of kinetic energy} and $\|\omega\|_1\le|\D|^{\frac{p-1}{p}}\|\omega\|_p$, we have 
\begin{align*}
    E_{p,\lambda}[\omega]\leq CH_0^{\frac{p-1}{p}}\|\omega\|_{p}^2 - \frac{1}{p\lambda}\|\omega\|_{p}^p = \|\omega\|_{p}^2 \left( CH_0^{\frac{p-1}{p}} - \frac{1}{p\lambda}\|\omega\|_{p}^{p-2} \right).
\end{align*}
Since $p>2$, this estimate is bounded above by taking 
$$m_0^{p-2}=\|\omega\|_{p}^{p-2} = 2C\lambda H_0^{\frac{p-1}{p}},$$
therefore,
\begin{align*}
    I_{\infty,\lambda}\geq - CH_0^{\frac{p-1}{p}}m_0^2 + \frac{1}{p\lambda}m_0^p >-\infty.
\end{align*}

Moreover, $I_{\infty,\lambda}<0$: For any nonzero $\omega \in K_{\infty}$, pick $t^{p-2}=2\lambda E[\omega]/\|\omega\|_p^p$, so that
\begin{align*}
    E_{p,\lambda}[t\omega]=t^2E[\omega] - \frac{t^p}{p\lambda}\|\omega\|_p^p = \frac{p-2}{p}t^2E[\omega]>0,
\end{align*}
hence $I_{\infty,\lambda}<0$.

Let $\omega_n\in K_{\infty}$ be a minimizing sequence to $I_{\infty,\lambda}$. For sufficiently large $n$, $E_{p,\lambda}[\omega_n]>0$. This implies 
\begin{align}
    \|\omega_n\|_{p}\leq (C\lambda H_0^{\frac{p-1}{p}})^{\frac{1}{p-2}}. \label{ineq:unconstrained uniform bound}
\end{align}
This uniform bound implies there exists $\omega_0\in K_{\infty}$ such that $\omega_n\rightharpoonup \omega_0$ in $L^p$. As in the proof of Theorem \ref{thm:exists of minimizer}, with $K_{\nu}$ replaced by $K_{\infty}$, the weak $L^p$ convergence is upgraded to strong $L^p$ convergence and $\omega_0$ is a minimizer to $I_{\infty,\lambda}$ in $K_{\infty}$. Thus $\omega_0\in S_{\infty,\lambda}$ and $S_{\infty}\neq\emptyset$.

Next, since $K_{\infty}=L^p(\D)$ is a linear space, every direction $\eta\in L^p(\D)$ is admissible at $\omega_0\in S_{\infty,\lambda}$, and the first variation of $E_{p,\lambda}$ vanishes:
\begin{align*}
    \int_{\D}\Big(\psi_0-\frac{1}{\lambda}|\omega_0|^{p-2}\omega_0\Big)\eta \ dx=0 \quad \tt{ for every } \eta\in L^p(\D).
\end{align*}
Proceeding as in Proposition \ref{prop:general structure},
we obtain that every $\omega\in S_{\infty,\lambda}$ is a solution
\begin{align}
    |\omega|^{p-2}\omega=\lambda \psi \quad \tt{ in } \D. \label{eqn:general structure for I infty}
\end{align}
The same argument as in Proposition \ref{prop:general structure}, applied with $\omega$ replaced by $|\omega|$, shows that every minimizer in $S_{\infty,\lambda}$ has constant sign.

Meanwhile,  a positive solution to \eqref{eqn:general structure for I infty} is equivalent to a solution of the system
\begin{align}
\left\{
\begin{aligned}
    -\Delta\psi & = \lambda^{\frac{1}{p-1}}\psi^{\frac{1}{p-1}} && \tt{ in } \D, \\
    \psi & = 0, && \tt{ on } \p \D,
\end{aligned}
\right. \label{eqn:comparison system}
\end{align}
The assumption $p>2$ implies that it is a sublinear system. By \cite{kajikiya2008comparison} it has at most one positive solution, and the same holds for the negative one.\footnote{Note that $p>2$ is precisely the range for which the exponent $\frac{1}{p-1}\in(0,1)$, ensuring that \eqref{eqn:comparison system} is sublinear. This is the setting covered by the comparison principle and the uniqueness of positive solutions in \cite{kajikiya2008comparison}, where the only requirement on the domain is that it be bounded.} 
Since $S_{\infty,\lambda}$ is nonempty and consists of functions of constant sign, we conclude $S_{\infty,\lambda}=\{\pm\omega_0\}$. Assume $\omega_0\ge0$ and set
\begin{align*}
    \nu_c:=\|\omega_0\|_{1}.
\end{align*}
In this setting, $\omega_0$ is the unique positive solution to the system \eqref{eqn:comparison system}.

\textit{\underline{Step 2: $\gamma=0\Longleftrightarrow\nu\geq\nu_c$.}}

$(\Longrightarrow)$ Suppose $\gamma=0$ for some $\omega\in S_{\nu,\lambda}$. Then \eqref{eqn:general structure of minimizer} gives $|\omega|^{p-2}\omega=\lambda\psi$, i.e. $\omega$ solves \eqref{eqn:general structure for I infty}. Replacing $\omega$ by $-\omega$ if necessary (and $\psi$ by $-\psi$), $\omega$ is a positive solution of \eqref{eqn:general structure for I infty} and hence of \eqref{eqn:comparison system}. 

By uniqueness $\omega=\omega_0$, so $\|\omega\|_{1}=\nu_c$. As $\omega\in K_{\nu}$, we get $\nu\geq\|\omega_0\|_{1}=\nu_c$.

$(\Longleftarrow)$ Suppose $\nu\geq\nu_c$, so that $\omega_0\in K_{\nu}$. Then
\begin{align*}
    I_{\nu,\lambda}\leq-E_{p,\lambda}[\omega_0]=I_{\infty,\lambda}\leq I_{\nu,\lambda},
\end{align*}
the last inequality holds because $K_{\nu}\subseteq K_{\infty}$. Hence $I_{\nu,\lambda}=I_{\infty,\lambda}$, and a minimizer $\omega\in S_{\nu,\lambda}$ (which is nonempty by Theorem \ref{thm:exists of minimizer}) is again a minimizer to $I_{\infty,\lambda}$, i.e. $\omega$ is also a minimizer to $I_{\infty,\lambda}$. Subtracting \eqref{eqn:general structure for I infty} from \eqref{eqn:general structure of minimizer} on $\{\omega\ne0\}$ gives $\lambda\gamma=0$, hence $\gamma=0$.

\textit{\underline{Step 3: Conclusion.}} Let $\omega\in S_{\nu,\lambda}$.

If $\nu\geq\nu_c$, then $\omega\in\{\pm\omega_0\}$ by Step 2, hence $\|\omega\|_{1}=\nu_c=\min\{\nu,\nu_c\}$.

If $\nu<\nu_c$, then $\gamma\neq 0$ for every $\omega\in S_{\nu,\lambda}$ by Step 2. Part (i) of Lemma \ref{lem:gamma sign pre study} excludes $\|\omega\|_{1}<\nu$, and since $\omega\in K_{\nu}$ we obtain $\|\omega\|_{1}=\nu$.

This proves $\|\omega\|_{1}=\min\{\nu,\nu_c\}$ in both cases.

\end{proof}

The number $\nu_c$ is defined as the mass of the unconstrained minimizer $\omega_0$, which a priori depends on $\lambda$ and $p$ through the equation $\omega_0$ solves. Such dependence can be pinned down by a simple substitution.

\begin{cor}\label{cor:nu c scaling}
    For $\D$ bounded and $p>2$, we have
    \begin{align}
        \nu_c=\lambda^{\frac{1}{p-2}}\|W_p\|_{1}, && I_{\infty,\lambda}=-\frac{p-2}{2p}\,\lambda^{\frac{2}{p-2}}\int_{\D}\Phi_p W_p \ dx, \label{eqn:recover of threshold nu_c and I_infty} 
    \end{align}
    where $W_p\geq 0$ and $\Phi_p$ is defined by 
    \begin{align*}
        W_p=\Phi_p^{\frac{1}{p-1}} \tt{ in } \D, && \Phi_p(x)=\int_{\D} G(x,y) W_p(y) \ dy.
    \end{align*}
\end{cor}
\begin{proof}
    Recall $\omega_0$ is the solution to system \eqref{eqn:comparison system}. Let $W_p=\lambda^{-\frac{1}{p-2}}\omega_0$, and $\Phi_p(x)=\int_{\D} G(x,y) W_p(y) \ dy = \lambda^{-\frac{1}{p-2}}\psi(x)$, then 
    \begin{align*}
        -\Delta\Phi_p=W_p=\Phi_p^{\frac{1}{p-1}} \tt{ in } \D, && \Phi_p=0 \tt{ on } \p \D.
    \end{align*}
    By \cite{kajikiya2008comparison}, $\Phi_p$ is the unique nonnegative solution to the system, so that $W_p$ is uniquely determined by $\D$ and $p$, which is independent from the choice of $\lambda$ and $\nu$. Therefore,
    \begin{align*}
        \nu_c=\|\omega_0\|_{1}=\lambda^{\frac{1}{p-2}}\|W_p\|_{1}.
    \end{align*}
    Finally, plug $\gamma=0$ into \eqref{eqn:minimizer Lp norm rewrite}, $\|\omega_0\|_{p}^{p}=2\lambda E[\omega_0]$. Then 
    \begin{align*}
        I_{\infty,\lambda} =-\frac{p-2}{p} E[\omega_0] = -\frac{p-2}{2p} \int_{\D} \omega_0\psi \ dx = -\frac{p-2}{2p}\,\lambda^{\frac{2}{p-2}}\int_{\D}\Phi_p W_p \ dx.
    \end{align*}
\end{proof}

\begin{remark}
    By \eqref{eqn:recover of threshold nu_c and I_infty}, for fixed $p>2$ the threshold $\nu_c$ is strictly increasing in $\lambda$ at a certain rate and tends to $+\infty$. Hence for fixed $\nu$ the constraint is strictly active as soon as $\lambda$ is large enough: the region where $\gamma=0$ is a large-mass regime, not a large-$\lambda$ one.
\end{remark}

\subsection{Monotonicity and continuity of $I_{(\cdot ),\lambda}$}

The same transition is visible in the map $\nu\mapsto I_{\nu,\lambda}$, which decreases strictly while the constraint is strictly active and is constant, equal to $I_{\infty,\lambda}$, once $\gamma=0$; Figure \ref{fig:Schematic_diagram_of_I_nu_lambda} draws it.

\begin{cor}\label{cor:monotonicity}
{Let \(p>1\), \(\lambda>0\), and let \(\D\) satisfy Definition \ref{def:weak_finite_volume_domain_assumption}, with \(\D\) bounded when \(p>2\). The map \(\nu\mapsto I_{\nu,\lambda}\) is non-increasing on \((0,\infty)\).}

{In addition, let \(\nu_c=\nu_c(p,\lambda,\D)\) be as in Theorem \ref{thm:phase transition} and set
\begin{align*}
    \nu_*:=\sup\{\nu\geq 0: I_{\nu,\lambda}=0\}.
\end{align*}
Then \(I_{\nu,\lambda}=0\) on \([0,\nu_*)\), \(I_{\nu,\lambda}<0\) on \((\nu_*,\infty)\), \(I_{\nu,\lambda}\) is identical with \(I_{\infty,\lambda}\) on \([\nu_c,\infty)\), and \(\nu\mapsto I_{\nu,\lambda}\) is strictly decreasing on \((\nu_*,\nu_c)\).}
\end{cor}
\begin{proof}
The map is non-increasing because \(K_{\nu_1}\subseteq K_{\nu_2}\) for \(\nu_1\le\nu_2\). 

Combine the non-increasing property and the choice of $\nu_*$,  \(I_{\nu,\lambda}=0\) on \((0,\nu_*)\), so that the first observation is trivial. The second observation is also trivial by the choice of $\nu_*$. As for the third property, it is sufficient to assume $p>2$. Let $\nu \geq \nu_c$, Case \ref{thm:gamma sign condition 2} of Theorem \ref{thm:gamma sign condition} gives $S_{\nu,\lambda}=\{\pm \omega_0\}$, therefore $I_{\nu_c,\lambda}=I_{\infty,\lambda} = I_{\nu,\lambda}$ is constant.

Finally, let \(\nu_*<\nu_1<\nu_2<\nu_c\). Pick \(\omega_1\in S_{\nu_1}\), by Theorem \ref{thm:gamma sign condition}, $\|\omega_1\|_1=\nu_1$. Suppose \(I(\nu_1)=I(\nu_2)\), then by 
\begin{align*}
    -E_{p,\lambda}[\omega_1]=I(\nu_1)=I(\nu_2),
\end{align*}
we have \(\omega_1\in S_{\nu_2}\), thus Theorem \ref{thm:gamma sign condition} also gives \(\|\omega_1\|_1=\nu_2\). Therefore $\nu_1=\nu_2$, a contradiction. Thus \(I_{(\cdot),\lambda}\) is strictly decreasing on \((\nu_*,\nu_c)\).

\end{proof}

We conclude this section by showing the continuity of $I_{(\cdot),\lambda}$, which gives a complete picture of this minimization problem.

{\begin{prop}\label{prop:continuous of I_nu}
For any \(p>1\) and \(\lambda>0\), the map \(\nu\mapsto I_{\nu,\lambda}(p)\) is continuous on \((0,\infty)\).
\end{prop}}
\begin{proof}
Using notations in Corollary \ref{cor:monotonicity}, it is trivial that $I_{(\cdot),\lambda}$ is continuous on $(0,\nu_*)$. Within $(\nu_*,\infty)$, since $I_{\nu,\lambda}<0$, then the observation \eqref{ineq:minimizing sequence uniformly bounded} implies
    \begin{align}
        I_{\nu,\lambda}=\inf\left\{ - E_{p,\lambda}[\omega] \mid \omega\in K_\nu \tt{ and } \|\omega\|_p\leq C \lambda^{\frac{2}{2p-1}}H_0^{\frac{2p-2}{2p^2-p}}\nu^{\frac{3}{2p-1}} \right\}. \label{def:alternative minimizing problem}
    \end{align}
    Doing so, for any $\tau$ sufficiently close to $\nu$, i.e. $\tau>\nu_*$, 
    \begin{align*}
        I_{\nu,\lambda} & =\inf\left\{ -E_{p,\lambda}[\omega] \mid \omega\in K_\nu \tt{ and } \|\omega\|_p\leq C \lambda^{\frac{2}{2p-1}}H_0^{\frac{2p-2}{2p^2-p}}\nu^{\frac{3}{2p-1}} \right\}, \\ 
        & =\inf\left\{ -E_{p,\lambda}\left[\frac{\nu}{\tau}\omega \right] \mid \omega\in K_\tau \tt{ and } \|\omega\|_p\leq C \lambda^{\frac{2}{2p-1}}H_0^{\frac{2p-2}{2p^2-p}}\nu^{\frac{4-2p}{2p-1}}\tau \right\}, \\
        & =\frac{\nu^2}{\tau^2} \inf\Bigg\{  -E_{p,\lambda}[\omega] - \frac{1}{p\lambda}\left( 1 - \frac{\nu^{p-2}}{\tau^{p-2}} \right)\|\omega\|_p^p \mid \\
        & \hspace{4 cm} \omega\in K_\tau \tt{ and } \|\omega\|_p\leq C \lambda^{\frac{2}{2p-1}}H_0^{\frac{2p-2}{2p^2-p}}\nu^{\frac{4-2p}{2p-1}}\tau \Bigg\}, \\ 
        & \geq \frac{\nu^2}{\tau^2} I_{\tau,\lambda} - C\frac{1}{p}\left| 1 - \frac{\nu^{p-2}}{\tau^{p-2}} \right|\lambda^{\frac{1}{2p-1}}H_0^{\frac{2p-2}{2p-1}}\nu^{\frac{4p-2p^2}{2p-1}+2}\tau^{p-2}.
    \end{align*}
    Thus
    \begin{align*}
        \liminf_{\tau\rightarrow\nu}\left( I_{\nu,\lambda} - I_{\tau,\lambda}\right) 
        & \geq  \lim_{\tau\rightarrow\nu}\left( \left(\frac{\nu^2}{\tau^2} -1\right)I_{\tau,\lambda} - C\frac{1}{p}\left| 1 - \frac{\nu^{p-2}}{\tau^{p-2}} \right|\lambda^{\frac{1}{2p-1}}H_0^{\frac{2p-2}{2p-1}}\nu^{\frac{4p-2p^2}{2p-1}+2}\tau^{p-2} \right), \\
        & = \lim_{\tau\rightarrow\nu}\left( \left(\frac{\nu^2}{\tau^2} -1\right)I_{\tau,\lambda} \right), \\
        & \geq -C\lim_{\tau\rightarrow\nu}\left( \left|\frac{\nu^2}{\tau^2} -1\right|\lambda^{\frac{1}{2p-1}}H_0^{\frac{2p-2}{2p-1}}\tau^{\frac{3p}{2p-1}}\right), \\
        & =0,
    \end{align*}
    where we used the lower bound for $I_{\tau,\lambda}$ given in \eqref{ineq:lower bound of I_nu}. On the other hand, by a similar argument,
    \begin{align*}
        \liminf_{\tau\rightarrow\nu}\left( I_{\tau,\lambda} - I_{\nu,\lambda}\right) 
        & \geq  \lim_{\tau\rightarrow\nu}\left( \left(\frac{\tau^2}{\nu^2} -1\right)I_{\nu,\lambda} - C\frac{1}{p}\left| 1 - \frac{\tau^{p-2}}{\nu^{p-2}} \right|\lambda^{\frac{1}{2p-1}}H_0^{\frac{2p-2}{2p-1}}\tau^{\frac{4p-2p^2}{2p-1}+2}\nu^{p-2} \right), \\
        & = \lim_{\tau\rightarrow\nu}\left( \left(\frac{\tau^2}{\nu^2} -1\right)I_{\nu,\lambda} \right), \\
        & =0.
    \end{align*}
    Hence, 
    \begin{align*}
        \lim_{\tau\rightarrow\nu}\left( I_{\tau,\lambda} - I_{\nu,\lambda}\right) =0,
    \end{align*}
    and we see $I_{(\cdot),\lambda}$ continuous on $(\nu_*,\infty)$. Therefore, if $\nu_*=0$ or $+\infty$, the proof is finished. Next, we assume $0<\nu_*<\infty$ in the following step.
    
    At the point $\nu_*$, we start from the right limit. Denote
    \begin{align*}
        I_{\nu_*+,\lambda}:=\lim_{\nu\downarrow\nu_*}I_{\nu,\lambda}
    \end{align*}
    be the right limit of $I_{(\cdot),\lambda}$ at $\nu_*$. Let $\{\nu_n\}$ be a sequence that decreasing to $\nu_*$ such that $I_{\nu_*+,\lambda}=\lim_{n}I_{\nu_n,\lambda}$. Since $I_{\nu_n,\lambda}<0$, by Theorem \ref{thm:exists of minimizer}, there exist $\omega_n\in S_{\nu_n}$ such that $E_{p,\lambda}[\omega_n]=-I_{\nu_n,\lambda}$ for all $n$. According to the estimate \eqref{ineq:minimizing sequence uniformly bounded}, $\{\omega_n\}$ is uniformly bounded in $L^p$, then there exists $\omega_0\in L^p$ such that 
    \begin{align*}
        \omega_n\rightharpoonup \omega_0 \tt{ in } L^p, \tt{ and } \|{\omega_0}\|_{L^1}\leq \liminf \nu_n = \nu_*.
    \end{align*}
    Notice that the tensor product  $\omega_n(x)\omega_n(y) \rightharpoonup\omega_0(x)\omega_0(y)$ in $L^p(\D\times \D)$, the volume condition \eqref{def:volume_condition} implies $E[\omega_n] \to E[\omega_0]$. 
    Since $\omega_0\in K_{\nu_*}$, then
    \begin{align*}
        I_{\nu_*,\lambda}\le -E_{p,\lambda}[\omega_0]
        \le \lim_{n\to\infty}\big(-E[\omega_n]\big)+\frac1{p\lambda}\liminf_{n\to\infty}\|\omega_n\|_p^p=\liminf_{n\to\infty}\big(-E_{p,\lambda}[\omega_n]\big) =I_{\nu_*+,\lambda} \leq I_{\nu_*}.
    \end{align*}
    This forces $I_{\nu_*}= I_{\nu_*+,\lambda}$. As for the left limit, fix \(\omega\in K_{\nu_*}\) and \(0<\eps<1\). For every \(\nu\ge(1-\eps)\nu_*\) one has \((1-\eps)\omega\in K_\nu\), so that
    \[
        \limsup_{\nu\uparrow\nu_*}I_{\nu,\lambda}\le -E_{p,\lambda}[(1-\eps)\omega].
    \]
    Letting \(\eps\downarrow0\) and then taking the infimum over \(\omega\in K_{\nu_*}\) gives
    \(\limsup_{\nu\uparrow\nu_*}I_{\nu,\lambda}\le I_{\nu_*,\lambda}\). Combine this with the non-increasing property, 
    \(I_{\nu_*-,\lambda}\geq I_{\nu_*,\lambda}\geq I_{\nu_*-,\lambda}\), where $I_{\nu_*-}$ represents the left limit of $I_{(\cdot),\lambda}$ at $\nu_*$. This finishes the continuity at $\nu_*$.

\end{proof}

\subsection{Proof of Theorem \ref{thm:phase transition} and \ref{thm:stable wrt particular function}}\label{sec:proofs}

\begin{proof}[Proof of Theorem \ref{thm:phase transition}]
    Combining Lemma \ref{lem:gamma sign pre study}, Theorem \ref{thm:gamma sign condition} and Corollary \ref{cor:nu c scaling}, we obtain Theorem \ref{thm:phase transition} as a direct consequence.
    
\end{proof}

\begin{remark}
By the first assertion of Theorem \ref{thm:phase transition}, every $\omega\in S_{\nu,\lambda}$ satisfies $\|\omega\|_1=\min\{\nu,\nu_c\}$. Hence the mass of a minimizer is independent of the choice of minimizer, even though the admissible class imposes only the inequality $\|\omega\|_1\le \nu$. Consequently, the constraint is saturated iff $\nu\le\nu_c$; it is strictly active (i.e. $\gamma\ne0$) iff $\nu<\nu_c$.
\end{remark}

\begin{prop}\label{prop:treshold converge}
    Let $\D$ be a bounded domain, $p>3$, $q=\frac{1}{p-1}\in(0,\frac{1}{2})$, and let $\Phi_p$ be the nonnegative solution of 
    \begin{align*}
        -\Delta\Phi_p=\Phi_p^q \tt{ in } \D, && \Phi_p=0 \tt{ on } \p\D, && \tt{ and } W_p=\Phi_p^{q},
    \end{align*}
    then we have 
    \begin{align*}
        \|W_p\|_{1} \to |\D| \tt{ as } p\to \infty.
    \end{align*}
    In fact, $W_p\to\mathbf 1_{\mathcal D}$ a.e.\ in $\mathcal D$, and hence, by Scheffé's lemma,
    \begin{align*}
        W_p \to \textbf{1}_{\D} \tt{ strongly in } L^1(\D).
    \end{align*}
\end{prop}
\begin{proof}
    Define a torsion function $w$ such that
    \begin{align*}
        -\Delta w= 1 \tt{ in } \D, \tt{ and } w=0 \tt{ on } \p \D.
    \end{align*}
    Then $w(x)=\int_{\D}G(x,y)dy>0$ and the estimate \eqref{ineq:sup estimate of stream fct} implies
    $$\|w\|_{L^\infty}\leq C(\D,p)H_0^{\frac{2p-2}{3p-2}}<\infty.$$
    
    \textit{\underline{Step 1: $\Phi_p$ bounded above.}} 
    {
    Since for every $x\in \D$,
    \begin{align*}
        \Phi_p(x) = \int_{\D} \Phi_p^{q}(y) G(x,y) \ dy \leq \|\Phi_p\|_{L^\infty}^{q} w(x),
    \end{align*}
    then 
    \begin{align*}
        \|\Phi_p\|_{L^\infty} \leq \|w\|_{L^\infty}^{\frac{1}{1-q}} \leq \max\{1,\|w\|_{L^\infty}^2\}:=M.
    \end{align*}
    where we used $\frac{1}{1-q}\in(1,2)$.
    }


    \textit{\underline{Step 2: $\Phi_p$ bounded below.}} 
    Let $v=\Phi_p^{1-q}$, the chain rule implies
    \begin{align*}
        -\Delta v & = (1-q)\Phi_p^{-q}(-\Delta\Phi_p)+q(1-q)\Phi_p^{-1-q}|\nabla\Phi_p|^2, \\
        & = (1-q)+q(1-q)\Phi_p^{-q-1}|\nabla\Phi_p|^2, \\ 
        & \ge (1-q)(-\Delta w).
    \end{align*}
    Thus $-\Delta\left( v-(1-q)w \right)\geq0$ so that the minimum of $v-(1-q)w$ attained on $\p\D$, which is $0$. Therefore, $v\geq (1-q)w$ on $\D$, we have
    \begin{align*}
        \Phi_p(x)=v^{\frac{1}{1-q}} \geq (1-q)^{\frac{1}{1-q}}w^{\frac{1}{1-q}} \geq \frac{1}{4}\min\{w,1\}^{2},
    \end{align*}
    where we used the assumption $1-q>\frac{1}{2}$.

    \textit{\underline{Step 3: Conclude the proof.}}
    For any $x\in \D$, there exists $r>0$ such that $B(x,r)\subseteq \D$ so that
    \begin{align*}
        \frac{1}{4}\min_{y\in B(x,r)} \{ w(y)^2 ,1 \} \leq \Phi_p(x) \leq {M},
    \end{align*}
    there exists a finite valued $L(x)$ such that 
    \begin{align*}
        |\log\Phi_p(x)| \leq L(x), \ \forall x\in \D.
    \end{align*}
    Since $q\to 0$ as $p\to \infty$, we have a pointwise limit
    \begin{align*}
        W_p(x)=\exp (q \log\Phi_p(x)) \to 1 \tt{ as } p\to \infty.
    \end{align*}
    Since $\D$ is bounded, $M\textbf{1}_{\D}$ is integrable. By the Lebesgue dominated convergence theorem, 
    \begin{align*}
        \lim_{p\to \infty}\|W_p\|_{1}=|\D|.
    \end{align*}
    
\end{proof}

\begin{proof}[Proof of Theorem \ref{thm:stable wrt particular function}]
    By Proposition \ref{prop:treshold converge}, $\nu_c(q)\to|\mathcal D|$ as $q\to\infty$. Since $\nu>|\mathcal D|$, we may choose $q\ge\max\{3,p\}$ such that $\nu\ge\nu_c(q)$.
    Therefore Theorem \ref{thm:phase transition} implies $S_{\nu,\lambda}(q)=\lambda^{\frac{1}{q-2}}\{\pm W_q\}$. Replacing $q$ by $\max\{q,p\}$ if necessary and applying Theorem \ref{thm:stable wrt minimizer}, we obtain an $L^q$-stable result.

    Finally, $|\D|<\infty$ and $q\geq p$ upgrade the $L^q$-stability to the $L^p$-stability \eqref{eqn:stable wrt particular function}.
    
\end{proof}

\appendix

\section{An Example on Periodic Finite Strips} \label{appendix:conter example}

Let $\D=(-L,L)\times(0,H_0)$ be a periodic finite strip. Note that $|\D|=2H_0L$.
Both main results therefore apply, and $\D$ is bounded as
required by Theorem~\ref{thm:phase transition} when $p>2$.

Let $p>2$ and $q=\frac1{p-1}$. We consider a positive solution $\Phi_p$ to the system
\begin{equation}
    -\Delta\Phi_p=\Phi_p^{q}\ \text{ in }\D,\qquad
    \Phi_p=0\ \text{ on }\partial\D,
    \label{eqn:strip profile}
\end{equation}
and $W_p=\Phi_p^{q}$. Since \eqref{eqn:strip profile} and $\D$ are invariant under translations
in $x_1$ and the positive solution is unique, $\Phi_p=\Phi_p(x_2)$ and
\begin{equation}
    -\Phi_p''=\Phi_p^{q}\ \text{ on }(0,H_0),\qquad \Phi_p(0)=\Phi_p(H_0)=0.
    \label{eqn:strip ODE}
\end{equation}
Since $\Phi_p(H_0-x_2)$ is again a solution of \eqref{eqn:strip ODE}, by uniqueness of solution $\Phi_p$ is symmetric with respect to $x_2=\frac{H_0}{2}$. 

Meanwhile, since $\Phi_p''<0$ in $(0,H_0)$, $\Phi_p$ attains its maximum at $x_2=\frac{H_0}{2}$ and $\Phi_p'>0$ in $(0,\frac{H_0}{2})$. Set $M=\Phi_p(\frac{H_0}{2})=\|\Phi_p\|_\infty$. Multiplying \eqref{eqn:strip ODE} by $\Phi'_p$ and integrating by parts,
\begin{align*}
    \frac{d}{dx_2} \left( \frac{1}{2}|\Phi_p'|^2 + \frac{1}{1+q}\Phi_p^{1+q} \right) =0,
\end{align*}
so that 
\begin{align*}
    \frac{1}{2}|\Phi_p'|^2 + \frac{1}{1+q}\Phi_p^{1+q} = \left( \frac{1}{2}|\Phi_p'|^2 + \frac{1}{1+q}\Phi_p^{1+q} \right)\Bigg|_{x_2=\frac{H_0}{2}} = \frac{1}{1+q}M^{1+q}.
\end{align*}
In particular, plugging in $\Phi_p(0)=\Phi_p(H_0)=0$, 
\begin{align}
    |\Phi_p'(0)|=|\Phi_p'(H_0)|=\sqrt{\frac{2}{1+q}}M^{\frac{1+q}{2}}. \label{eqn:example identity}
\end{align}
In addition, let $s=\Phi_p(x_2)$,
\begin{align}
\begin{aligned}
    \frac{H_0}{2} = & \int_{0}^{\frac{H_0}{2}} 1 \ dx_2 = \int_{0}^{M} \frac{1}{\Phi_p'(x_2)} \ ds = \sqrt{\frac{1+q}{2}}\int_{0}^{M} \frac{1}{\sqrt{M^{1+q}-s^{1+q}}} \ ds, \\
    = & \sqrt{\frac{1+q}{2}} M^{\frac{1-q}{2}}\int_{0}^{1}\frac{1}{\sqrt{1-t^{1+q}}} \ dt, \\
    = & M^{\frac{1-q}{2}}\sqrt{\frac{\pi}{2(1+q)}}\frac{\Gamma(\frac{1}{1+q})}{\Gamma(\frac{1}{1+q}+\frac{1}{2})},\\
    = & M^{\frac{1-q}{2}}\sqrt{\frac{\pi (p-1)}{2p}}\frac{\Gamma(\frac{p-1}{p})}{\Gamma(\frac{3p-2}{2p})}. 
\end{aligned}
\label{eqn:example of M}
\end{align}
Therefore, combining \eqref{eqn:example identity} and \eqref{eqn:example of M}, we have
\begin{align*}
    \|W_p\|_{1}& = \int_{\D}(-\Delta \Phi_p) \ dx = -\int_{\p\D}\p_n\Phi_p \ ds_x,\\
    & = 2L (\p_{x_2}\Phi_p(0)-\p_{x_2}\Phi_p(H_0)), \\
    & = 4L \sqrt{\frac{2(p-1)}{p}}\left( \frac{1}{H_0}\sqrt{\frac{2 \pi (p-1)}{p}}\frac{\Gamma(\frac{p-1}{p})}{\Gamma(\frac{3p-2}{2p})} \right)^{-\frac{p}{p-2}}.
\end{align*}
Thus the threshold for $p>2$ is
\begin{align*}
    \nu_c(p) = 4L \lambda^{\frac{1}{p-2}}\sqrt{\frac{2(p-1)}{p}}\left( \frac{1}{H_0}\sqrt{\frac{2 \pi (p-1)}{p}}\frac{\Gamma(\frac{p-1}{p})}{\Gamma(\frac{3p-2}{2p})} \right)^{-\frac{p}{p-2}}.
\end{align*}
By $\cfrac{\Gamma(1)}{\Gamma(\frac{3}{2})}=\cfrac{2}{\sqrt{\pi}}$,
\begin{align*}
    \nu_c(p) \to 2LH_0 = |\D|.
\end{align*}
This concludes the example.

\bibliographystyle{plain}
\bibliography{sample}

\end{document}